\documentclass{amsart}
\usepackage[utf8]{inputenc}

\usepackage{amssymb,amsmath, amsthm, amsfonts}
\usepackage{mathrsfs}
\usepackage[ruled,linesnumbered]{algorithm2e}

\usepackage[margin=1in]{geometry}
\usepackage{graphicx, subcaption}
\usepackage[dvipsnames]{xcolor}
\usepackage{tikz-cd}

\usepackage{hyperref}
\hypersetup{
    colorlinks=true,
    linkcolor = blue,
    citecolor = blue,
    urlcolor = blue
}

\usepackage[alphabetic]{amsrefs}
\BibSpecAlias{misc}{webpage}

\def\rk{\mathop{\rm rk}\nolimits}

\def\spann{\mathop{\rm span}\nolimits}

\def\trace{\mathop{\rm trace}}
\def\im{\mathop{\rm im}}
\def\conv{\mathop{\rm conv}}

\def\length{{\rm length}}

\def\py{{\rm py}}
\def\qp{{\rm qp}}
\def\qr{{\rm qr}}
\def\codim{{\rm codim}}

\newcommand{\bbZ}{\mathbb{Z}}
\newcommand{\bbQ}{\mathbb{Q}}
\newcommand{\bbR}{\mathbb{R}}
\newcommand{\bbC}{\mathbb{C}}

\newcommand{\bbP}{\mathbb{P}}

\newcommand{\cV}{\mathcal{V}}

\newtheorem{theorem}{Theorem}[section]
\newtheorem{corollary}[theorem]{Corollary}
\newtheorem{lemma}[theorem]{Lemma}
\newtheorem{proposition}[theorem]{Proposition}
\newtheorem{defn}[theorem]{Definition}
\theoremstyle{definition}
\newtheorem{example}[theorem]{Example}
\newtheorem{conjecture}[theorem]{Conjecture}

\newtheorem{remark}[theorem]{Remark}

\usepackage{spectralsequences} 
\usepackage{tikz}
\usetikzlibrary{decorations.pathreplacing,matrix}
\tikzset{ 
table/.style={
  matrix of math nodes,
  row sep=-\pgflinewidth,
  column sep= 100\pgflinewidth,
  nodes={rectangle,text width=3em,align=center},
  text depth=1.25ex,
  text height=2.5ex,
  nodes in empty cells,
  ampersand replacement=\&
}
}

\usepackage{pdfpages}

\title{Pythagoras Numbers of Biquadratic Forms}

\author{Grigoriy Blekherman}
\address[Blekherman]{School of Mathematics, Georgia Institute of Technology}
\email{greg@math.gatech.edu}

\author{Alex Dunbar}
\address[Dunbar]{School of Mathematics, Georgia Institute of Technology}
\email{adunbar30@gatech.edu}

\author{Keru Zhou}
\address[Zhou]{School of Mathematics, Georgia Institute of Technology}
\email{kzhou315@gatech.edu}
\thanks{Grigoriy Blekherman was partially supported by the Simons Travel Award for Mathematicians SFI-MPS-TSM-00023534. }
\begin{document}

\begin{abstract}
    Biquadratic forms, equivalently quadratic forms on Segre varieties $\bbP^m \times \bbP^n$, play a distinguished role in the study of sums of squares of polynomials. We study the \emph{Pythagoras numbers} of such forms, defined as the minimal number $r$ such that every quadratic form on the Segre variety which is a sum of squares can be written as a sum of at most $r$ squares of linear forms on the Segre variety. Exact Pythagoras numbers of real varieties are known in very few cases. We show that the Pythagoras number in the case $m = 2, n\geq 2$ is $2n+2$, providing a new infinite family where the exact Pythagoras number is determined. For additional small values of $m$ and $n$, we provide lower and upper bounds on the Pythagoras number, improving the current state of the literature. We also study ranks of extreme rays of the dual cone of sums of squares in the case $m =2$. We determine its Hankel index, which is the minimal rank $r>1$ of an extreme ray. For $n = 3$, we construct the entire range of possible ranks of extreme rays and for small values of $n\geq 4$ we construct a large interval in this range. 
\end{abstract}

\maketitle

\section{Introduction}

Sums of squares of real polynomials are a central object of study in real algebraic geometry. Hilbert explicitly characterized the cases for which nonnegativity of a real polynomial is equivalent to the existence of a sum of squares decomposition \cite{Hilbert1888}. Nonnegative biquadratic forms, i.e., nonnegative polynomials which are homogeneous of degree 2 in two disjoint sets of variables, are an important class of nonnegative polynomials due to their connection with positive linear mappings and quantum computing \cite{choi_positive_1975,klep_there_2019,buckley_new_2020,klep_cross-positive_2026}. Additionally, biquadratic forms provide many classical examples of nonnegative polynomials that are not sums of squares; see \cite[Section 4c]{delzell_concrete_2000} for an overview.

Recent work has studied nonnegativity properties of classes of polynomials through algebraic and geometric properties of the underlying variety \cite{blekherman_sums_2015,blekherman_sums_2017,blekherman_sums_2021}.  If $X \subseteq \bbP^r$ is a nondegenerate totally real projective variety with coordinate ring $R = \bbR[X]$, define the sum of squares (SOS) cone 

\[\Sigma_X = \left\{f \in R_2 \; \middle \vert \; f = \sum_{i = 1}^k h_i^2, \quad h_i \in R_1\right\}.\]
With this notation, SOS biquadratic forms correspond to the case where $X$ is the Segre embedding of $\bbP^m \times \bbP^n$ in $\bbP^{(m+1)(n+1)-1}$. 

The set $\Sigma_X \subseteq R_2$ is a closed convex cone, and we are interested in studying its convex geometry. One property of interest is the \emph{Pythagoras number} of $X$, defined as the minimal $k$ such that every $f \in \Sigma_X$ can be expressed as the sum of at most $k$ squares of elements of $R_1$. Determining the Pythagoras number has received attention since Hilbert's original paper \cite{Hilbert1888}, where it was shown that any nonnegative quartic form in three variables is the sum of at most three squares. A more modern exposition of Hilbert's proof is given in \cite{bayer-fluckiger_hilberts_2000} and \cite{pfister_elementary_2012} provides an alternative proof of the result. The number of such representations of ternary quartics is studied in \cite{powers_new_2004,scheiderer_hilberts_2009}. In general, Pythagoras numbers are difficult to compute exactly; however, they are known for several cases, including varieties of minimal degree \cite{blekherman_low-rank_2017}, varieties of almost minimal degree \cite{broglia_gram_2017,han_quadratic_2025}, and Veronese embeddings of $\bbP^2$ of small degree \cite{blekherman_pythagoras_2025}. Bounds for specific cases are also known, including all Veronese embeddings of $\bbP^2$ \cite{scheiderer_sum_2017}, the second Veronese embedding of $\bbP^4$ \cite{laplagne_pythagoras_2025}, and general real projective varieties \cite{blekherman_sums_2021}. The case of biquadratic forms has been studied recently using combinatorial techniques in \cite{chen_sos_2026,cui_sum_2026,xu_narrowing_2026,qi_biquadratic_2026,qi_new_2026,qi_weak_2026,qi_three-edges_2026,qi_exact_2026,qi_second-order_2026}. 

Another property of interest is related to the dual cone of $\Sigma_X$. A linear functional $L \in \Sigma_X^*$ defines a quadratic form $Q_L$ on $R_1$ via $Q_L(f) = L(f^2)$, and we define the rank of $L$ to be the rank of the quadratic form $Q_L$. If every nonnegative element of $R_2$ is a sum of squares, then every extreme ray of $\Sigma_X^*$ corresponds to evaluation at a real point of $X$ and therefore $\rk L = 1$ for every extreme ray $L \in \Sigma_X^*$. If there are nonnegative elements of $R_2$ which are not sums of squares, then there are extreme rays of $\Sigma_X^*$ which have rank at least two. Such ranks of extreme rays have been studied in \cite{blekherman_extreme_2017,blekherman_sums_2017,blekherman_sums_2024}. 

\subsection{Main Results} We study Pythagoras numbers and ranks of extreme rays of $\Sigma_X^*$ for the case where $X$ is the image of the Segre embedding $\bbP^m \times \bbP^n \hookrightarrow \bbP^{(m+1)(n+1) - 1}$. For notational brevity, we denote this variety by $X_{m,n}$ and assume throughout that $m\leq n$.  

Since the varieties $X_{1,n}$ are varieties of minimal degree and $X_{2,2}$ is an arithmetically Cohen-Macaulay variety of almost minimal degree, sums of squares quadratic forms on these varieties are well-understood \cite{blekherman_sums_2021,han_quadratic_2025}. Our point of departure is the case of $X_{2,n}$, where $n \geq 3$. 

\begin{theorem}\label{thm:IntroTheoremX2n}
Let $n \geq 3$ and $X = X_{2,n}$ be the image of the Segre embedding $\bbP^2 \times \bbP^n \hookrightarrow \bbP^{3n+2}$. The following statements hold:

\begin{enumerate}

\item  $\py(X) = 2n + 2$. 
\item  $\Sigma_{X}^*$ has an extreme ray of rank $4$.
\item  If $L \in \Sigma_X^*$ is an extreme ray and $\rk L \neq 1$, then $\rk L \geq 4$ and 

\[{1 + \rk L \choose 2} \leq 1 + 3{n+1 \choose 2}. \]
\end{enumerate}

\end{theorem}

Notably, $\lim_{n \to \infty}\frac{1}{n}\py(X_{2,n}) = 2$, while the analogous limit for the combinatorial lower bound of \cite{qi_exact_2026} has a value of $5/3$. The statements of Theorem \ref{thm:IntroTheoremX2n} are proved in Theorem \ref{thm:PythagorasX2nComputation}, Proposition \ref{prop:HankelUpperBound}, and Corollary \ref{cor:SegreHankel}. 

To prove the upper bound of $2n+2$ for the Pythagoras number in Theorem \ref{thm:PythagorasX2nComputation}, we follow a strategy similar to \cite{legat_low-rank_2023,blekherman_pythagoras_2025,blekherman_spurious_2024}. If $\py(X) > 2n+2$, then the set of sums-of-$2n+2$-squares would have boundary in the interior of the cone $\Sigma_X$. A general point on this boundary will be the minimizer of the distance function from a form that is a sum of exactly $2n+3$ squares. Optimality conditions for this minimization problem then relate to the syzygies of the $2n+2$ bilinear forms; see Section \ref{sec:OptimalitySyzygies} for details.

To understand these syzygies and ultimately derive a contradiction, we develop the following \emph{compression lemma}, which may be of independent interest. Let $W$ be a subspace of $\mathbb{C}^{3 \times (n+1)}$ with $r=\dim W\leq n+1$ and suppose that $W$ does not contain a rank $1$ matrix, i.e. $\bbP W\cap X_{2,n}=\emptyset$. Let $\mathbb{C}[W]$ be the graded polynomial ring of $W$. The emptiness of this intersection can have an \emph{algebraic certificate in degree two} if the restriction of $I(X)_2$ to $W$ is equal to $\mathbb{C}[W]_2$. If the algebraic certificate does not exist, then there is a non-trivial linear functional $L:\mathbb{C}[W]_2\rightarrow \mathbb{C}$ which vanishes on the restriction of $I(X)_2$. The linear functional $L$ defines a bilinear form $B_L$ on $\mathbb{C}[W]_1$ via $B_L(f,g) =L(fg)$. If the bilinear form $B_L$ has full rank then we show that the matrices in $W$ have a nontrivial common kernel, and therefore after a change of basis $W$ can be \emph{compressed}, i.e. we can regard $W$ as a subspace of $\mathbb{C}^{3 \times n}$. See Lemma \ref{lem:CompressionLemma} for the full statement. 

The lower bound of $\py(X_{2,n}) \geq 2n+2$ is proved using the \emph{quadratic persistence} of $X_{m,n}$. The quadratic persistence $\qp(X)$ of a variety $X \subseteq \bbP^r$, introduced in \cite{blekherman_sums_2021}, is the minimal cardinality $k$ of a set of closed points $\Gamma = \{p_1,\ldots, p_k\} \subseteq X$ such that the ideal defining the linear projection away from $\Gamma$ contains no quadratic polynomials. In symbols,
\[\qp(X) = \min \left\{k \; \middle \vert \; I(\pi_\Gamma(X))_2 = 0, \, \Gamma \subseteq X,\, |\Gamma| = k \right\}.\]
The quadratic persistence of $X$ leads to a lower bound on the Pythagoras number 
\[\py(X) \geq r+1 - \qp(X).\]

Using the fact that $X_{m,n}$ is the toric variety embedded by the polytope $\Delta_m \times \Delta_n$, we project away from torus invariant points to bound $\qp(X_{m,n})$ in terms of $\qp(X_{m,n-1})$. This leads to the following general upper bound on $\qp(X_{m,n})$ and lower bound on $\py(X_{m,n})$.

\begin{theorem}\label{thm:IntroThmQP}
    For $m,n \geq 2$, we have that $\qp(X_{m,n}) \leq 3 +mn - (m+n)$ and $\py(X_{m,n}) \geq 2(m+n-1)$.
\end{theorem}

For $m = 2$, the upper bound on the quadratic persistence is tight and we obtain $\qp(X_{2,n}) = n+1$ in Corollary \ref{cor:ExactQP2n}. The upper bound on the quadratic persistence is not tight for larger values of $m$. For small values of $(m,n)$, we use the computer algebra system \texttt{Macaulay2} \cite{grayson_macaulay2_nodate} to compute tighter upper bounds on the value of $\qp(X_{m,n})$. Notably, these upper bounds have matching lower bounds in all computed cases except for  $(m,n) = (3,6),(3,9),$ and $(3,12)$. The computed quadratic persistence values and corresponding lower bounds on the Pythagoras number for small values of $(m,n)$ are displayed in Table \ref{tab:ComputedBoundsIntro}.

\begin{table}
\begin{tabular}{c||c|c|c}
$(m,n)$ & Quadratic Persistence & Pythagoras Number Lower Bound & Pythagoras Number Upper Bound\\
\hline
$(2,n)$ & $n+1$ & $2n+2$ & $2n+2$\\
\hline
$(3,3)$ & 6& 11 \cite{qi_second-order_2026} 
& 12\\
$(3,4)$ & 7  & 13 & 15\\
$(3,5)$ & 8 &  16 & 18\\
$(3,6)^*$ & 10 & 18 & 21\\
$(3,7)$ & 11 & 21 & 24\\
$(3,8)$ & 12 & 24 & 27\\
$(3,9)^*$ & 14 & 26 & 30\\
$(3,10)$ & 15 & 29& 33\\
$(3,11)$ & 16 & 32& 36\\
$(3,12)^*$ & 18 & 34 & 39\\
\hline
$(4,4)$ & 8 & 17 & 20\\
$(4,5)$ & 10 & 20& 24\\
$(4,6)$ & 12 & 23 & 28\\
$(4,7)$ & 13 & 27 &32\\
$(4,8)$ & 15 & 30 & 36\\
$(4,9)$ & 16 & 34 & 40\\
$(4,10)$ & 18 & 37 & 43\\
\hline
$(5,5)$ & 12 & 24 & 29\\
$(5,6)$ & 14 & 28 & 33\\
$(5,7)$ & 15 & 33 & 38\\
$(5,8)$ & 17 & 37 & 42\\
$(5,9)$ & 19 & 41 & 47\\
\hline
$(6,6)$ & 16 & 33 & 39\\
$(6,7)$ & 18 & 38 & 44\\
$(6,8)$ & 20 & 43 & 49
\end{tabular}
\caption{Computed quadratic persistence and bounds on Pythagoras numbers for small values of $(m,n)$. The rows marked with an asterisk indicate that the quadratic persistence is a computed upper bound.  All other values of quadratic persistence are exact. When $m = 2$, the Pythagoras number is computed by Theorem \ref{thm:PythagorasX2nComputation}. When $m = 3$, the upper bound on the Pythagoras number is derived from Corollary \ref{cor:TighterUpperBoundsKnowing2n}, while for $m \geq 4$ the upper bound comes from Proposition \ref{prop:DimBoundsPy}.}\label{tab:ComputedBoundsIntro}
\end{table}

Beyond the specific cases listed in Table \ref{tab:ComputedBoundsIntro} above, we use dimension counting arguments to provide asymptotic bounds on $\py(X_{m,n})$.

\begin{theorem}\label{thm:IntroThmAsymptotics}
For fixed $m$, as $n\to \infty$, 

\[\left(1-\frac{1}{\sqrt{2}}\right)mn + o(n) \leq \py(X_{m,n}) \leq \frac{\sqrt{2m^2 + 6m + 4}}{2} n + o(n).\]

When $m = n$ and $n \to \infty$,

\[\left(1-\frac{1}{\sqrt{2}}\right)n^2 + o(n^2) \leq \py(X_{n,n}) \leq \frac{1}{\sqrt{2}}n^2 + o(n^2).\]

\end{theorem}

Finally, we study the ranks of extreme rays of $\Sigma_{X}^*$ when $X = X_{2,n}$. We show that the minimal rank of an extreme ray (that is not a point evaluation) is $4$. Our main result here is a computational verification of the existence of extreme rays of every rank between $4$ and $n +2$ for $n \leq 60$. When $n = 3$, this produces extreme rays of all possible ranks $1,4,$ and $5$. When $n \geq 4$, the upper bound on the maximum rank of an extreme ray is strictly larger than $n+2$, see Remark \ref{rem:ExtremeRayRankUpperBound}. For arbitrary varieties $X$, there can be gaps in the ranks of extreme rays of $\Sigma_X^*$, that is, integers between the Hankel index and largest possible rank of an extreme ray which are not realizable as the rank of an extreme ray \cite{blekherman_extreme_2017}. However, we observe no such gaps between the Hankel index and $n+2$ for $X_{2,n}$. 

\begin{theorem}\label{thm:introThmExtremeRays}
Let $2 \leq n \leq 60$ and $4\leq r\leq n+2$. There is an extreme ray of $\Sigma_{X_{2,n}}^*$ of rank $r$. 
\end{theorem}

The proof of Theorem \ref{thm:introThmExtremeRays} is computational and constructs, for small values of $n$, extreme rays of rank $n + 2$ in the cone $\Sigma_{X_{2,n}}^*$; see Proposition \ref{thm:ExtremeRaynplus2}. To get the desired result, we show in Corollary \ref{cor:SegreLift} that the existence of extreme rays of rank $r$ in $\Sigma_{X_{2,n}}^*$ implies the existence of extreme rays of rank $r$ in $\Sigma_{X_{2,k}}^*$ for $k \geq n$. 

All \texttt{Macaulay2} code used in the paper can be found at 

\begin{equation}\label{eq:GithubLink}
\text{
\url{https://github.com/Alex-Dunbar/PythagorasNumbersBiquadratics}
}
\end{equation}

\subsection{Organization} The paper is organized as follows. Section \ref{sec:GeneralPyBounds} recalls general bounds on the Pythagoras numbers of varieties and specializes to the case of Segre varieties $X_{m,n}$. Section \ref{sec:QuadraticPersistence} studies the quadratic persistence of the varieties $X_{m,n}$. Section \ref{sec:PyX2n} proves the upper bound on $\py(X_{2,n})$. Finally, Section \ref{sec:ExtremeRayRanks} studies the Hankel spectrahedra of the varieties $X_{m,n}$. 

\subsection{Notation and Conventions}

If $A \subseteq \bbR^n$ is a subset, then $\mathrm{int}(A)$ denotes the interior of $A$, $\overline{A}$ denotes the closure of $A$, and $\partial A = \overline{A}\setminus \mathrm{int}(A)$ denotes the boundary of $A$, all with respect to the Euclidean topology. 

If $V$ is a real vector space, $V^*$ denotes the dual vector space. Similarly, if $K\subseteq V$ is a convex cone, then $K^* \subseteq V^*$ is the dual cone $K^* = \{L \in V^* \; \vert \; L(v) \geq 0 \text{ for all } v \in K\}$. A set $F$ of positive multiples of an element of a convex cone $K$, i.e. $F = \{\lambda v \; | \; \lambda \geq 0\} \subseteq K$, is called an extreme ray of $K$ if for any $v_1,v_2 \in K$ with $v_1+ v_2 \in F$, we have that $v_1,v_2$ are positive scalar multiples of $v$. We confuse notation and say that $v \in K$ is an extreme ray if $\{\lambda v \; \vert \; \lambda \geq 0\}$ is an extreme ray of $K$. 

All varieties $X$ are assumed to be projective and embedded $X \subseteq \bbP^r$. We denote by $S$ the coordinate ring of the ambient projective space, $I(X)$ the ideal defining $X$, and $R(X)$ the coordinate ring of $X$. The dependence on $X$ may be dropped if the variety is clear from context. For $d \geq 0$, the $d^{th}$ graded pieces of $S,I,$ and $R$ are $S_d,I_d,$ and $R_d$, respectively. A variety $X$ is \emph{totally real} if $X(\bbR)$ is Zariski dense in $X$. If $X$ is irreducible, it is totally real if and only if it has a smooth real point. A variety is \emph{nondegenerate} if it is not contained in a hyperplane. If $\Gamma = \{p_1,p_2,\ldots, p_k\}\subseteq X$ is a set of closed points, then we denote the projection away from $\Gamma$ by $\pi_\Gamma(X)$. 

If $X$ is a totally real variety, $\Sigma_X \subseteq R_2$ is the convex cone of quadratic forms on $X$ which are sums of squares of elements of $R_1$. If $p\in \Sigma_X$, we define the $\emph{length}$ of $p$ to be 

\[\length(p) = \min\left\{k \; \middle \vert \; p = \sum_{i = 1}^k h_i^2\, \text{ with } h_1,h_2,\ldots, h_k \in R_1\right\}.\]

A nondegenerate variety satisfies property $N_{2,p}$ if its homogeneous ideal is generated by quadrics and the first $p$ steps in its minimal free resolution are given by matrices of linear forms. It follows from \cite[Corollary 5.2]{eisenbud_regularity_2006} that if $X$ satisfies $N_{2,p}$ and $W \subseteq R_1$ is a basepoint free linear series on $X$ of codimension at most $p$, then $\langle W \rangle_2 = R_2$. 

If $P \subseteq \bbR^d$ is a lattice polytope, we denote by $X_P$ the toric variety embedded by $P \cap \bbZ^d$. That is, if $(\bbC^*)^d$ is the $d$-dimensional algebraic torus, then 

\[X_P = \overline{\{(t^\alpha)_{\alpha \in P\cap \bbZ^d} \; \vert \; t\in (\bbC^*)^d \}} \subseteq \bbP^{|P\cap \bbZ^d|-1}.\]
Here, we use multinomial notation $t^\alpha = \prod_{i = 1}^d t_i^{\alpha_i}$ and the bar denotes Zariski closure. We frequently work with the standard simplex $\Delta_n \subseteq \bbR^n$, defined as $\Delta_n = \conv(0,e_1,e_2,\ldots, e_n)$, where $e_i$ is the $i^{th}$ standard basis vector of $\bbR^n$.

Finally, if $(m,n),(m',n') \in \bbZ^2$, we write $(m,n)\leq (m',n')$ to mean that $m\leq m'$ and $n\leq n'$.

\subsection{AI Usage} Generative AI tools, primarily ChatGPT and Gemini, were used in the preparation of this work. Specifically, the statement and proof of Lemma \ref{lem:CompressionLemma} were suggested by AI and the construction in Proposition \ref{thm:ExtremeRaynplus2} was inspired by an example provided by AI in the $n = 3$ case. AI tools were also used to assist with proofreading. The authors take full responsibility for the correctness and presentation of results.  

\section{General Bounds on Pythagoras Numbers}\label{sec:GeneralPyBounds}

There are several known general bounds on Pythagoras numbers, which we recall here in the setting of Segre embeddings. Recall that we set $X_{m,n}$ to be the image of $\bbP^m \times \bbP^n \hookrightarrow \bbP^{(m+1)(n+1) - 1}$ under the Segre embedding. 

First, \cite{blekherman_sums_2021} provides an upper bound on the Pythagoras number of a variety in terms of the dimension of the degree two piece of the coordinate ring. This upper bound is similar to bounds from the general theory of semidefinite programming \cite[Chapter II.13]{barvinok_course_2002}, \cite{pataki_rank_1998}. On the other hand, dimensionality constraints lead to a lower bound on $\py(X_{m,n})$.

\begin{proposition}[cf. {\cite[Theorem 1.1]{blekherman_sums_2021}}]\label{prop:DimBoundsPy}
    The following bounds on the Pythagoras number hold:
    \begin{itemize}
    \item $\displaystyle{{\py(X_{m,n})+1 \choose 2} < {m +2 \choose 2}{n+2 \choose 2}}$
    \item $\displaystyle{{(m+1)(n+1) +1 \choose 2} - {(m+1)(n+1)-\py(X_{m,n})+1 \choose 2} \geq {m+2 \choose 2}{n+2 \choose 2}}$
    \end{itemize}
    \end{proposition}

\begin{proof}
By \cite[Theorem 1.1]{blekherman_sums_2021}, ${\py(X_{m,n}) + 1 \choose 2} < \dim R_2$, where $R$ is the coordinate ring of $X_{m,n}$. The first statement then follows since elements of $R_2$ are precisely biquadratic forms and therefore $\dim  R_2 = {m +2 \choose 2}{n+2 \choose 2}$. 

If $r = \py(X_{m,n})$, then the image of the map from rank $r$ symmetric matrices of size $(\dim R_1) \times (\dim R_1)$ to $R_2$ needs to cover $\Sigma_{X_{m,n}}$. Recall that $\Sigma_{X_{m,n}}$ is full dimensional in $R_2$. Since the dimension of $k\times k$ symmetric matrices of corank $c$ is given by ${k+1 \choose 2} - {c+1 \choose 2}$, we get the following:

\[{\dim R_1 + 1 \choose 2} - {(\dim R_1 -\py(X_{m,n})) + 1 \choose 2} \geq \dim R_2.\]

Substituting $\dim R_1 = (m+1)(n+1)$ and $\dim R_2 = {m+2 \choose 2}{n+2 \choose 2}$ yields

\[{(m+1)(n+1) +1 \choose 2} - {(m+1)(n+1)-\py(X_{m,n})+1 \choose 2} \geq {m+2 \choose 2}{n+2 \choose 2}.\]
\end{proof}

The formulas in Proposition \ref{prop:DimBoundsPy} imply the asymptotic results of Theorem \ref{thm:IntroThmAsymptotics}.

\begin{proof}[Proof of Theorem \ref{thm:IntroThmAsymptotics}]

    For fixed $m$, substituting into the upper bound gives, as $n \to \infty$, 

    \[\py(X_{m,n}) \leq \frac{-1 + \sqrt{1 + 2(m+2)(m+1)(n+2)(n+1)}}{2} = \frac{\sqrt{2m^2 + 6m + 4}}{2}n + o(n).\]

    Similarly, when $m = n$ and $n \to \infty$,

    \[\py(X_{m,n}) \leq \frac{-1 + \sqrt{1 + 2(n^4 + o(n^4))}}{2} = \frac{1}{\sqrt{2}}n^2 + o(n^2).\]

    Finally, for the lower bounds, the second statement of Proposition \ref{prop:DimBoundsPy} gives

    \[-\py(X_{m,n})^2 + (2(m+1)(n+1)+1)\py(X_{m,n}) - \frac{(m+2)(n+2)(m+1)(n+1)}{2} \geq 0,\]
    and 
    \[\py(X_{m,n}) \geq \frac{2(m+1)(n+1) + 1 - \sqrt{2mn(m+1)(n+1)+1}}{2}.\]

    For fixed $m$, as $n \to \infty$, this implies that $$\py(X_{m,n})\geq \left((m+1)-\sqrt{m(m+1)/2}\right)n + o(n) \geq \left(1-\frac{1}{\sqrt{2}}\right)mn + o(n).$$ For $m = n$ and $n \to \infty$, we get $\py(X_{m,n}) \geq \left(1-\frac{1}{\sqrt{2}}\right)n^2 +o(n^2)$.
\end{proof}

While the dimension counting bounds are useful for determining asymptotic bounds on Pythagoras numbers, we are also interested in bounds for specific cases. The toric structure of the variety $X_{m,n}$ gives such an upper bound. 

\begin{proposition}\label{prop:UpperBoundParallelLines}
    $\py(X_{m,n})\leq m(n+1) + 1.$
\end{proposition}

\begin{proof}
The variety $X_{m,n}$ is the toric variety embedded by the polytope $\Delta_m \times \Delta_n$. By \cite[Corollary 2.15]{blekherman_sums_2021}, $\py(X_{m,n})$ is at most one more than the number of parallel lines needed to cover all lattice points of $\Delta_m \times \Delta_n$. The following $m(n+1)$ parallel lines cover the lattice points of $\Delta_m\times \Delta_n$:

\[\begin{aligned}
L_{1,0} = \spann \{(0,0), (e_1,0)\} & \\
L_{1,j} = \spann \{(0,e_j), (e_1,e_j)\} & \text{ for } j = 1,\ldots,n\\
L_{i,0} = \spann \{(e_i-e_1,0), (e_i,0)\} &\text{ for } i = 2,\ldots, m  \\
L_{i,j} = \spann \{(e_i-e_1,e_j), (e_i,e_j)\} & \text{ for } i = 2,\ldots, m \text{ and } j = 1,\ldots, n.
\end{aligned}\]
\end{proof}

We will show below in Corollary \ref{cor:TighterUpperBoundsKnowing2n} that $\py(X_{m,n})\leq m(n+1)$. However, this relies on knowing the exact Pythagoras number of $X_{2,n}$, which we obtain using the bound $\py(X_{2,n})\leq 2n+3$.

\section{Quadratic Persistence of $X_{m,n}$}\label{sec:QuadraticPersistence}

In this section, we study the quadratic persistence of the varieties $X_{m,n}$. Section \ref{sec:QPBackground} provides background on quadratic persistence, Section \ref{sec:QPInductive} provides bounds on the quadratic persistence of $X_{m,n}$ derived from its toric structure, and Section \ref{sec:QPComputations} presents the results of computational experiments. 

\subsection{Background on Quadratic Persistence}\label{sec:QPBackground}

In this section, we collect results from \cite{blekherman_sums_2021}. 

\begin{defn}[{\cite{blekherman_sums_2021}}]\label{def:QuadraticPersistence}
Let $X \subseteq \bbP^r$ be a variety. The \emph{quadratic persistence} of $X$, denoted $\qp(X)$, is the minimum cardinality $k$ of a set of closed points $\Gamma = \{p_1,p_2,\ldots, p_k\} \subseteq X$ such that the ideal of $\pi_\Gamma(X)$, the variety obtained by projection away from $\Gamma$, contains no quadrics. 
\end{defn}

The quadratic persistence of a totally real variety is a useful quantity for obtaining a lower bound on the Pythagoras number of the variety. Roughly speaking, if $X \subseteq \bbP^r$ is a nondegenerate irreducible totally real variety and $\Gamma$ is a set of $k$ points realizing the quadratic persistence of $X$, then the projection $\pi_\Gamma$ induces a map on coordinate rings which embeds sums of squares on $\bbP^{r-k}$ as a face of $\Sigma_X$; see \cite[Theorem 1.3]{blekherman_sums_2021} for details. Since $\py(\bbP^{r-k}) = r-k+1$, this gives

\begin{equation}\label{eq:PyLowerBoundFromQP}
\py(X) \geq r + 1 - \qp(X).
\end{equation}

The quadratic persistence of a variety is bounded in terms of the dimension of the degree 2 component of the defining ideal and the codimension of the variety. The next proposition records these bounds in the case of Segre varieties $X_{m,n}$. 

\begin{proposition}[{\cite[Corollary 3.7]{blekherman_sums_2021}}]\label{prop:QpLowerBoundFromCodim}
The quadratic persistence of $X_{m,n}$ satisfies the following lower bound.

\begin{equation}\label{eq:QpLowerBoundFromCodim}\qp(X_{m,n}) \geq \min \left\{ k \in \bbZ \; \middle\vert \; {m+1 \choose 2}{n+1 \choose 2} \leq mnk - \frac{k(k-1)}{2}\right\}.\end{equation}

When $m\geq 2$, this implies

\[\qp(X_{m,n}) \geq n+1.\]

For an upper bound,

\begin{equation}\label{eq:QpUpperBoundFromIdealDim}{\qp(X_{m,n}) +1 \choose 2}\leq {m+1 \choose 2}{n+1 \choose 2}.\end{equation}

\end{proposition}

\begin{proof}
Equation \eqref{eq:QpLowerBoundFromCodim} follows from the fact that for any nondegenerate irreducible $X \subseteq \bbP^r$, $\dim I(X)_2 \leq \qp(X)\codim(X) - {\qp(X) \choose 2}$.  

For the second claim, we compute directly that for $m\geq 2$, substituting $k = n$ into the right-hand side of the inequality defining the set in \eqref{eq:QpLowerBoundFromCodim} and simplifying gives

\[4\left({m+1 \choose 2}{n+1 \choose 2} -mn^2 + {n\choose 2}\right)= ((m+1)m - 4m +2)n^2 + ((m+1)m - 2)n > 0 \text{ for }  n\geq 1.\]

Finally, the upper bound \eqref{eq:QpUpperBoundFromIdealDim} follows from the general upper bound ${\qp(X) + 1 \choose 2} \leq \dim_\bbC I(X)_2$ \cite[Corollary 3.7]{blekherman_sums_2021} and the fact that the degree 2 part of the ideal of the Segre variety $X_{m,n}$ has dimension ${m+1\choose 2}{n+ 1 \choose 2}$.
\end{proof}

The last results from \cite{blekherman_sums_2021} that we need will be helpful in establishing an upper bound on $\qp(X_{m,n})$ via induction. First, we recall the following definition.

\begin{defn}
Let $X \subseteq X' \subseteq \bbP^r$ be nested subvarieties. The \emph{quadratic residual} of $X$ in $X'$ is given by $\qr(X,X') = \dim I(X)_2 - \dim I(X')_2$.
\end{defn}

\begin{theorem}[{\cite[Theorem 5.4, Proposition 5.7]{blekherman_sums_2021}}]\label{thm:QuadraticResidualUpperBoundsQP}
Let $X\subseteq \bbP^r$ be a nondegenerate irreducible variety. Suppose that $X' \subseteq \bbP^r$ is a cone containing $X$ such that 

\begin{enumerate}
\item for a vertex $q \in X'$, the projections of $X$ and $X'$ away from $q$ are equal, $\pi_q(X') = \pi_q(X)$, and
\item the projection $\pi_q\vert_X:X \dashrightarrow \pi_q(X)$ is birational, and
\item $\qr(X,X') \leq \qp(X')$.
\end{enumerate}

Then, $\qp(X) = \qp(X')$.
\end{theorem}

The technical hypotheses in Theorem \ref{thm:QuadraticResidualUpperBoundsQP} ensure that the quadratic persistence of $X'$ is realized by a set of general points on $X$. To illustrate Theorem \ref{thm:QuadraticResidualUpperBoundsQP}, we provide an example using toric varieties. This example provides the mechanism of our ultimate proof of an upper bound on $\qp(X_{m,n})$ in Proposition \ref{prop:QpRecursiveUpperBound}. 

\begin{example}[{\cite[Remark 5.10]{blekherman_sums_2021}}]\label{ex:ToricQRExample}
Let $P \subseteq \bbR^d$ be a lattice polytope, $v \in P \cap \bbZ^d$ a vertex and $P' = \conv(v+e_0,P\cap \bbZ^d \setminus v) \subseteq \bbR\times \bbR^d$. Informally, $P'$ is the polytope in $(d+1)$-dimensional space obtained by moving a vertex of $P$ to lie in the new dimension. Assume that $P$ and $\conv(P\cap \bbZ^d \setminus v)$ are both $d$-dimensional polytopes. 

Now, $P$ and $P'$ have the same number of lattice points so that $X_P$ and $X_{P'}$ lie in the same ambient projective space. Additionally, $X_P \subseteq X_{P'}$ since for any $\alpha \in P \cap \bbZ^d$ and $t \in (\bbC^*)^d$, we have $t^\alpha = (1,t)^{(0,\alpha)}$ if $\alpha \neq v$ and $t^v = (1,t)^{(1,v)}$. Next, if $q \in X'$ is the torus-invariant point corresponding to the vertex $v + e_0$ of $P'$, then $\pi_q(X_{P'}) = \pi_q(X_P)$ since both are equal to the toric variety embedded by $P\cap \bbZ^d \setminus v$. Finally, the restriction $\pi_q\vert_{X_P}:X_p \dashrightarrow \pi_q(X_P)$ is birational since $P$ and $\conv(P\cap \bbZ^d \setminus v)$ are both $d$-dimensional and therefore $X$ and $\pi_q(X_P)$ both contain copies of $(\bbC^*)^d$, identified under $\pi_q\vert_{X_P}$.

So, if $\qr(X_P,X_{P'}) \leq \qp(X_{P'})$, then $\qp(X_P) = \qp(X_{P'})$. The quadratic residual $\qr(X_P,X_{P'})$ can be computed in terms of the lattice points of $P$ and $P'$. Indeed, 

\[\qr(X_P,X_{P'}) = \dim I(X_P)_2 - \dim I(X_{P'})_2 = |(P' \cap \bbZ^{d+1}) + (P' \cap \bbZ^{d+1})| - |(P \cap \bbZ^d) + (P \cap \bbZ^d)|.\]

If $P$ and $P'$ are $2$-normal polytopes, then every element of $2P \cap \bbZ^{d}$ is an element of $P \cap \bbZ^d + P \cap \bbZ^d$ and similarly for $P'$. So, in this case, 

\[\qr(X_P,X_{P'}) = |2P' \cap \bbZ^{d+1}| - |2P \cap \bbZ^d|.\]
\end{example}

\subsection{Inductive Bounds on $\qp(X_{m,n})$}\label{sec:QPInductive}

We now establish a bound on $\qp(X_{m,n+1})$ in terms of $\qp(X_{m,n})$. 

\begin{proposition}\label{prop:QpRecursiveUpperBound}
    Fix $m \geq 2$. Then $\qp(X_{m,n+1})\leq (m-1) + \qp(X_{m,n})$.
\end{proposition}

\begin{proof}
Consider the following polytopes: 

\[\begin{aligned}
P' &= \conv\left(\Delta_m \times \Delta_n \times \{0\} \cup \{(0,0,1)\}\right) &\subseteq \bbR^m \times \bbR^n \times \bbR^1,\\
P'' &= \conv\left(\Delta_m \times \Delta_n \times \{(0,0)\} \cup \{(0,0,(1,0)),(e_1,0,(0,1))\}\right) &\subseteq \bbR^m \times \bbR^n \times \bbR^2,\\
Q &= \conv\left(\Delta_m \times \Delta_n \times \{0\} \cup \{(0,0,1),(e_1,0,1)\}\right) &\subseteq \bbR^m \times \bbR^n \times \bbR^1.  
\end{aligned}\]

Let $X_{P'},X_{P''},$ and $X_Q$ be the corresponding toric varieties. Note that $\qp(X_{m,n+1}) \leq (m-1)+ \qp(X_{Q})$ since $Q$ is the projection of $\Delta_m \times \Delta_{n+1}$ away from $m-1$ lattice points. Note also that $X_{P'}$ is a cone over $X_{m,n}$ and that $X_{P''}$ is a cone over $X_{P'}$. In particular, we have that $\qp(X_{m,n}) = \qp(X_{P'}) = \qp(X_{P''})$. By Example \ref{ex:ToricQRExample} applied to the vertex $(e_1,0,1)$ of $Q$, it therefore suffices to show that $\qr(X_{Q},X_{P''}) \leq \qp(X_{P''}) = \qp(X_{m,n})$. 

We compute the number of lattice points in $2P',2P'',$ and $2Q$:

\[|2P' \cap \bbZ^{m+n+1}| = |2(\Delta_m \times \Delta_n)\cap \bbZ^{m+n}| + |\Delta_m \times \Delta_n \cap \bbZ^{m+n}| + 1 = {m+2 \choose 2}{n+2 \choose 2} + (m+1)(n+1) + 1,\]

\[|2P'' \cap \bbZ^{m+n+2}| = |2P' \cap \bbZ^{m+n+1}| + |P' \cap \bbZ^{m+n+1}| + 1 = {m+2\choose 2}{n+2 \choose 2} + 2(m+1)(n+1) + 3,\]
and

\[\begin{aligned}
|2Q \cap \bbZ^{m+n+1}| &= |2(\Delta_m \times \Delta_n) \cap \bbZ^{m+n}| + |(\Delta_m \times \Delta_n) \cup ((e_1 +\Delta_m) \times \Delta_n) \cap \bbZ^{m+n}| + |\{(0,0,2),(e_1,0,2),(2e_1,0,2)\}|\\
&= {m+2\choose 2}{n+2\choose 2} + (2(m+1)(n+1) - (n+1)) + 3.
\end{aligned}.\]

So, $\qr(X_Q,X_{P''}) = |2P'' \cap \bbZ^{m+n+2}| - |2Q \cap \bbZ^{m+n+1}| = n+1$. By Proposition \ref{prop:QpLowerBoundFromCodim}, since $m\geq 2$, $\qp(X_{P''}) = \qp(X_{m,n}) \geq n+1$. 

It therefore follows that $\qp(X_{m,n+1}) \leq (m-1) + \qp(X_{Q}) = (m-1) + \qp(X_{m,n})$.
\end{proof}

The inductive bound of Proposition \ref{prop:QpRecursiveUpperBound} immediately gives an upper bound on $\qp(X_{m,n})$ and a lower bound on $\py(X_{m,n})$ in terms of $m$ and $n$. 

\begin{corollary}\label{cor:GeneralSegreQPBounds}
For $m,n \geq 2$, we have that $\qp(X_{m,n}) \leq 3 +mn - (m+n)$ and $\py(X_{m,n}) \geq 2(m+n-1)$.
\end{corollary}

\begin{proof}
From repeated applications of Proposition \ref{prop:QpRecursiveUpperBound}, we have 

\[\begin{aligned}\qp(X_{m,n}) &\leq (m-1)(n-2) + \qp(X_{m,2})\\
&\leq (m-1)(n-2) + (m-2) + \qp(X_{2,2})\\ &\leq 3 + (m-2) + (m-1)(n-2)\\
\end{aligned}\]

For the second part, 

\[\begin{aligned}
\py(X_{m,n}) \geq (m+1)(n+1) - \qp(X_{m,n}) \geq 2(m+n-1).
\end{aligned}\]
\end{proof}

\begin{remark}
    The bound on quadratic persistence in Corollary \ref{cor:GeneralSegreQPBounds} provides tighter upper bounds than those given by Proposition \ref{prop:QpLowerBoundFromCodim} for small values of $m,n$. However, as $m$ and $n$ grow, the upper bound given by Proposition \ref{prop:QpLowerBoundFromCodim} has leading term $\frac{1}{\sqrt{2}}mn$, while the bound in Corollary \ref{cor:GeneralSegreQPBounds} has leading term $mn$. 
\end{remark}

When $m = 2$, the lower bound from Proposition \ref{prop:QpLowerBoundFromCodim} matches the upper bound from Corollary \ref{cor:GeneralSegreQPBounds}.

\begin{corollary}\label{cor:ExactQP2n}
    $\qp(X_{2,n}) = n+1$ for all $n \geq 2$.
\end{corollary}

\subsection{Computing Upper Bounds on Quadratic Persistence}\label{sec:QPComputations}

Corollary \ref{cor:ExactQP2n} establishes that the lower bound on $\qp(X_{2,n})$ determined by \eqref{eq:QpLowerBoundFromCodim} is tight. However, in general, there is a gap between this lower bound and the upper bound determined by Corollary \ref{cor:GeneralSegreQPBounds}. In this subsection, we investigate the tightness of the lower bound computationally using \texttt{Macaulay2}.

Recall that if $X \subseteq \bbP^r$ is a variety with $I(X)_2 = \langle f_1,f_2,\ldots, f_s\rangle$,  $\Gamma = \{q_1,q_2,\ldots, q_k\} \subseteq X$, and $f \in I(X)_2$, then $f$ gives a function on $\pi_\Gamma(X)$ if and only if $f$ is singular at $q$. So, the dimension of the space of quadrics on $\pi_\Gamma(X)$ is given by 

\[\dim I(\pi_\Gamma(X))_2 = \dim I(X)_2 - \rk \begin{bmatrix} (\nabla f_1(q_1))^\top &   \dots & (\nabla f_1(q_k))^\top\\ \vdots &  \ddots & \vdots\\ (\nabla f_s(q_1))^\top & \dots &(\nabla f_s(q_k))^\top\end{bmatrix}.\]

We call the rank of the matrix of gradient evaluations at $k$ points the \emph{sampled loss}. For the variety $X_{m,n}$, the sampled loss at a sample of $k$ random points is denoted $\texttt{sampledLoss}(m,n,k)$. The corresponding \texttt{Macaulay2} function in the code accompanying the paper (see \eqref{eq:GithubLink}) has the same name. Arithmetic in the accompanying \texttt{Macaulay2} code is performed over $\bbQ$. 

Since the Segre varieties $X_{m,n}$ are easily parametrized, we can sample a set of $k$ points and compute the sampled loss of quadrics. A sample of $k$ points on $X_{m,n}$ such that the rank of the matrix of gradient evaluations is equal to $\dim I(X)_2$ certifies that $\qp(X_{m,n}) \leq k$. Note that a generic collection of $\qp(X_{m,n})$ many points computes $\qp(X_{m,n})$, though there may be quadrics in $I(X)_2$ singular at all points in a special collection of size $\qp(X_{m,n})$.

\begin{theorem}\label{thm:ComputedQPs}
Let $k(m,n)$ be the lower bound on the quadratic persistence of $X_{m,n}$ obtained by \eqref{eq:QpLowerBoundFromCodim}. We have that $k(m,n) = \qp(X_{m,n})$ in the following cases:

\begin{enumerate}
\item $m = 4$, $4\leq n\leq 10$,
\item $m = 5$, $5\leq n\leq 9$,
\item $m = 6$, $6\leq n \leq 8$,
\item $m = 3$, $3 \leq n \leq 11$ and $n \neq 6,9$.
\end{enumerate}
For $m = 3$ and $n = 6,9,12$, we have that $k(m,n) \leq \qp(X_{m,n})\leq k(m,n)+1$.
\end{theorem}

\begin{proof}
We compute that \texttt{sampledLoss}$(m,n,k(m,n)) = {m+1\choose 2}{n+1 \choose 2}$ for all cases of equality. In the exceptional cases $(m,n) = (3,6),(3,9),$ and $(3,12)$, we compute that \texttt{sampledLoss}$(m,n,k(m,n)) = {m+1\choose 2}{n+1 \choose 2} -1$ and \texttt{sampledLoss}$(m,n,k(m,n)+1) = {m+1\choose 2}{n+1 \choose 2}$. 
\end{proof}

We emphasize that our computations showed that in the exceptional cases of $X_{3,6},X_{3,9},$ and $X_{3,12}$ all share the property that if $\Gamma$ is a set of points of size $k(3,n)$, then $\dim I(\pi_\Gamma(X_{3,n})) = 1$. Moreover, we note that quadrics are lost maximally until the last step. Table \ref{tab:QuadLoss36} below shows the loss of quadrics for the case of $X_{3,6}$. The loss for $X_{3,9}$ and $X_{3,12}$ are analogous.  

\begin{table}[h]
\begin{tabular}{c||c|c|c|c|c|c|c|c|c|c}
$|\Gamma|$ & 1 & 2 & 3 & 4 & 5 & 6 & 7 & 8 & 9 $=k(3,6)$ & 10\\
\hline
Expected $\dim I(\pi_\Gamma(X_{3,6}))_2$ & 108&91&75&60&46&33&21&10&0&0\\
Computed $\dim I(\pi_\Gamma(X_{3,6}))_2$ & 108&91&75&60&46&33&21&10&1&0
\end{tabular}
\caption{Loss of Quadratics Under Projection for $X_{3,6}$}\label{tab:QuadLoss36}
\end{table}

The computations in Theorem \ref{thm:ComputedQPs} support the following conjecture. 

\begin{conjecture}
For all $n\geq 1$, the quadratic persistence of $X_{3,n}$ is given by $\qp(X_{3,n}) = \left\lceil \frac{4(n+1)}{3}\right\rceil$.
\end{conjecture}

\section{The Pythagoras Number of $X_{2,n}$}\label{sec:PyX2n}

In this section, we prove that $\py(X_{2,n}) = 2n+2$. Note that it follows from Proposition \ref{prop:UpperBoundParallelLines} and Corollary \ref{cor:ExactQP2n} that $2n+2\leq \py(X_{2,n}) \leq 2n+3$. We follow a strategy similar to \cite{blekherman_pythagoras_2025} to show that the lower bound is tight. If $\py(X_{2,n}) = 2n+3$, then for a general enough point $p$ on the boundary of the set of sums of at most $2n+2$ squares, $p$ is the local minimum of the distance to some biquadratic form $q$ which is a sum of no fewer than $2n+3$ squares. Optimality conditions for this distance minimization are then related to the syzygies of the forms $h_i$ where $p = \sum_{i = 1}^{2n+2}h_i^2$ (see Section \ref{sec:OptimalitySyzygies}).  By leveraging the structure of the syzygies of the forms $h_i$ derived in Section \ref{sec:CompressionLemma}, we are able to derive a contradiction to these optimality conditions, therefore showing that $\py(X_{2,n})\leq 2n+2$. 

\subsection{Relating Optimality Conditions and Syzygies} \label{sec:OptimalitySyzygies}

In this section, we introduce the technique relating upper bounds on Pythagoras numbers to an optimization problem and syzygies of the forms involved in an SOS decomposition. Similar techniques have appeared in \cite{blekherman_pythagoras_2025} for Pythagoras number computations and in \cite{blekherman_spurious_2024,legat_low-rank_2023} to prove nonexistence of spurious local minima for certain sums of squares programs. 

Set $k = 2n+2$ and suppose for the sake of a contradiction that $\py(X_{2,n}) = k+1 = 2n+3$. Consider the map  

\begin{equation}\label{eq:sum-of-k-squares}\sigma_{k}:R_1^k \to R_2 \qquad \sigma_k(h_1,h_2,\ldots, h_k) = \sum_{i=1}^kh_i^2.\end{equation}
Note that the differential of this map at a point $h = (h_1,h_2,\ldots, h_k) \in R_1^k$ is given by 

\begin{equation}\label{eq:sum-of-k-squares-differential}\mathrm{d}_h \sigma_k: R_1^k \to R_2 \qquad \mathrm{d}_h \sigma_k(g_1,g_2,\ldots, g_k) = 2\sum_{i = 1}^k h_ig_i.\end{equation}

Since $\sigma_k(h) = 0$ implies that $h = 0$ and since $\sigma_k(\lambda h) = \lambda^2 \sigma_k(h)$ for all $\lambda \in \bbR$, the map $\sigma_k$ induces a map on projective spaces $\bbP(R_1^k) \to \bbP(R_2)$, and is therefore closed. We show that $\im \sigma_k$ has interior in $R_2$.

\begin{proposition}\label{prop:SigmaHasInterior}
If $h_1,h_2,\ldots, h_{2n+2} \in R_1$ are generic, then $\langle h_1,h_2,\ldots, h_{2n+2}\rangle_2 = R_2$. In particular, the differential $\mathrm{d}_h \sigma_k$ has full rank and $\im(\sigma_k)$ has interior.
\end{proposition}

\begin{proof}
We construct forms $h_1,h_2,\ldots, h_{2n+2}$ such that $\langle h_1,h_2,\ldots, h_{2n+2}\rangle_2 = R_2$. Let $\{z_{i,j}\; \vert \; 1\leq i\leq 3, 1\leq j \leq n+1\}$ be a basis of $R_1$ so that the ideal of $X_{2,n}$ is generated by the $2\times 2$ minors of the matrix $Z = (z_{i,j})$. Consider the following $2n+2$ forms in $R_1$: 

\begin{itemize}
    \item $z_{1,j} - z_{2,j+1}$ for $1\leq j\leq n$,
    \item  $z_{3,j}$ for $2\leq j \leq n+1$,
    \item $z_{1,n+1} - z_{3,1}$, and 
    \item $z_{2,1}$,
\end{itemize} 
and let $J \subseteq R$ be the ideal that they generate. There is a basis $u_1,u_2,\ldots, u_{n+1}$ of $(R/J)_1$, where $u_j$ is the image of $z_{1,j}$ under the quotient map. It suffices to show that for any $1\leq i,j\leq n+1$, the product $u_iu_j = 0$ in $R/J$. 

We first show that any product $u_{i}u_j = 0$ in $R/J$ if $i = 1$ or $i = n+1$. For $i = 1$ and $j = 1,2,\ldots, n$,

\[u_1u_j = z_{1,1}z_{2,j+1} = z_{1,j+1}z_{2,1} = 0,\]
where the first equality uses $z_{1,j} \equiv z_{2,j+1} \mod J$, the second equality uses the vanishing of $2 \times 2$ minors, and the last equality uses $z_{2,1} \equiv 0 \mod J$. 

Similarly, 

\[u_1u_{n+1} = z_{2,2}z_{3,1} = z_{3,2}z_{2,1} = 0,\]
and for $2\leq i \leq n$,

\[u_iu_{n+1} = z_{1,i}z_{3,1} = z_{1,1}z_{3,i} = 0,\]
and
\[u_{n+1}^2 = z_{1,n+1}z_{3,1} = z_{1,1}z_{3,n+1} = 0.\]

To conclude, note that in $R/J$, if $2\leq i,j \leq n$, there is the equality

\[u_iu_j = z_{1,i}z_{2,j+1} = z_{1,j+1}z_{2,i} = u_{j+1}u_{i-1}.\]
So, in $R/J$, any product $u_iu_j$ is either equal to $u_1u_k$ or $u_ku_{n+1}$ for some $1\leq k \leq n+1$. In either case, $u_iu_j = 0$, and therefore $(R/J)_2 = 0$. 
\end{proof}

 Since $\im \sigma_k$ is a full-dimensional semialgebraic set in $R_2$ and $\im \sigma_k$ is a proper subset of $\Sigma_{X_{2,n}}$ by hypothesis, the boundary of the closure of its interior, $\partial \, \overline{\mathrm{int} \left(\im \sigma_k\right)}$, has codimension one in $R_2$. Since $\sigma_k$ is a closed map, elements of $\partial \,\overline{\mathrm{int} \left(\im \sigma_k\right)}$ are sums of $k$ squares.  Our next result describes generic points $p = \sum_{i = 1}^kh_i^2$ on the intersection of this boundary with the interior of the cone of sums of squares.  

\begin{proposition}\label{prop:BasepointFreeAndGenerateHyperplane}
Set $M = \partial \, \overline{\mathrm{int} \left(\im \sigma_k\right)} \cap \mathrm{int}(\Sigma_{X_{2,n}})$ to be the intersection of the boundary of the closure of the interior of the set of sums of $k$ squares with the interior of the cone of sums of squares. Let $p = \sum_{i = 1}^k h_i^2$ be a general element of $M$. Then, $\langle h_1,h_2,\ldots, h_k\rangle_1$ is basepoint free and $\langle h_1,h_2,\ldots, h_k\rangle_2$ is a hyperplane in $R_2$.
\end{proposition}

\begin{proof}
By Sard's theorem (\cite[Theorem 9.6.2]{bochnak_real_1998} for the semialgebraic version) applied to the restriction of $\sigma_k$ to the semialgebraic strata of $\sigma_k^{-1}(M)$, the set of points $p \in M$ for which the differential drops rank is measure zero in $M$. Outside of this set, for $p = \sum_{i = 1}^k h_i^2$, we have that 
\[\rk \mathrm{d}_h\sigma_k = \dim T_p M = \dim R_2 - 1.\]

Combined with the formula for the differential \eqref{eq:sum-of-k-squares-differential}, this implies that $\langle h_1,h_2,\ldots, h_k \rangle_2$ is a hyperplane in $R_2$. To see that basepoint-freeness is also generic, note that if $\langle h_1,h_2,\ldots, h_k\rangle_1$ had a real basepoint, then $p = \sum_{i = 1}^k h_i^2$ would have a zero, contradicting the assumption that $p$ lies in the interior of $\Sigma_{X_{2,n}}$. 
A complex basepoint $z$ makes $p$ singular at both $z$ and $\bar{z}$, which is a codimension-two condition on $p$. Thus it is not satisfied by generic $p$ on $M$.

\end{proof}

Our technique for proving an upper bound on the Pythagoras number relates the geometry described in Proposition \ref{prop:BasepointFreeAndGenerateHyperplane} to an optimization problem. Fix $M = \partial \, \overline{\mathrm{int}(\im \sigma_k)} \cap \mathrm{int}(\Sigma_{X_{2,n}})$ and let $p = \sum_{i =1}^kh_i^2 \in M$ be a general point in $M$. Note that since $\langle h_1,h_2,\ldots, h_k\rangle_2$ is a hyperplane in $R_2$, there is a nonzero linear functional $L \in R_2^*$ which annihilates this hyperplane. Let $f\in R_2$ be such that $L(g) = \langle f,g\rangle$ for all $g \in R_2$. Then, since $p \in M$, for sufficiently small $\epsilon > 0$, either $p + \epsilon f$ or $p - \epsilon f$ is a sum of exactly $k+1$ squares. Let $q = q(\epsilon) \in \{p\pm \epsilon f\}$ be a sum of exactly $k+1$ squares. For $\epsilon > 0$ sufficiently small, $p$ is a local minimizer of $\|q-g\|^2$ over $g \in \im(\sigma_k)$.

Relating the optimality conditions for the distance minimization to the image of $\sigma_k$ to the forms $h_1,h_2,\ldots, h_k$ yields the following theorem. 

\begin{theorem}[cf {\cite[Proposition 3.3]{blekherman_pythagoras_2025}}]\label{thm:PythagorasContradictionSetup}
Suppose that $\py(X_{2,n}) = k+1$ and let $p = \sum_{i = 1}^k h_i^2$ be a general element of $M = \partial \overline{\mathrm{int}(\im \sigma_k)} \cap \mathrm{int}(\Sigma_{X_{2,n}})$. Let $q \in \mathrm{int}(\Sigma_{X_{2,n}})$ be a sum of exactly $k +1$ squares such that $p$ is a minimizer of $\|q-f\|^2$ over $f \in \im \sigma_k$. Set $L \in R_2^*$ to be the linear functional $L(f) = \langle q-p, f \rangle$ and set $Q_L$ to be the quadratic form on $R_1$ defined by $Q_L(f) = L(f^2)$. Then, 

\begin{enumerate}
\item $L(g) = 0$ for all $g \in \langle h_1,h_2,\ldots, h_k\rangle_2$
\item If $a_1,a_2,\ldots, a_k \in R_1$ are such that $\sum_{i = 1}^k h_ia_i = 0$, then $L\left(\sum_{i = 1}^k a_i^2\right)\leq 0$. If, in addition, $L\left(\sum_{i = 1}^k a_i^2\right) = 0$, then $a_i \in \ker Q_L$ for each $i = 1,2,\ldots, k$. 
\item $L \not \in \pm \Sigma_{X_{2,n}}^*$
\item The length of $p$ is $k = 2n +2$. 
\end{enumerate}
\end{theorem}

\begin{proof}
We examine the optimality conditions for the point $p$.  For $a \in R_1^k$ and $\epsilon >0$ sufficiently small, 

\[\begin{aligned}
\|q-\sigma_k(h+\epsilon a)\|^2 &= \left\|(q-p) - \left(2\epsilon \sum_{i =1}^k h_ia_i + \epsilon^2 \sum_{i = 1}^k a_i^2\right)\right\|^2\\
&= \|q-p\|^2 - 4\epsilon L\left(\sum_{i = 1}^k h_ia_i\right) + \epsilon^2\left(-2L\left(\sum_{i = 1}^k a_i^2\right) + 4\left\|\sum_{i = 1}^k h_ia_i\right\|^2\right) + O(\epsilon^3).
\end{aligned}\]

Condition (1) is the first-order optimality condition. 

Define two quadratic forms on $R_1^k$ by $\psi(a) = -2L(\sum_{i = 1}^k a_i^2)$ and $\varphi(a) = 4\|\sum_{i = 1}^k h_ia_i\|^2$. Second-order optimality implies that $\psi+ \varphi$ is positive semidefinite. So, the restriction of $\psi$ to the kernel of $\varphi$ must be positive semidefinite. Moreover, if $a \in R_1^k$ has $\psi(a) = \varphi(a) = 0$, then by the positive semidefiniteness of $\psi + \varphi$ it follows that $a \in \ker(\psi + \varphi)$ and therefore for any $g \in R_1^k$, 

\[-2L\left(\sum_{i = 1}^kg_i a_i\right) + 4\left\langle \sum_{i = 1}^k h_ia_i, \sum_{i = 1}^k h_ig_i\right\rangle = -2L\left(\sum_{i = 1}^kg_i a_i\right) = 0.\]
In particular, it follows that each $a_i \in \ker Q_L$. Therefore condition (2) holds. 

For condition (3), note that if $p \in \mathrm{int}(\Sigma_{X_{2,n}})$, then since $L$ vanishes on $\langle h_1,h_2,\ldots, h_k\rangle_2$, it cannot be the case that the vanishing set of $L$ is a supporting hyperplane of $\Sigma_{X_{2,n}}$. Finally, for condition (4), suppose that $p$ has length at most $k-1$. By (3), there exists $a \in R_1$ with $L(a^2) > 0$. But then, for $\epsilon >0$ sufficiently small, $p + \epsilon a^2$ has length at most $k$ and 

\[\|q-(p+\epsilon a^2)\|^2 = \|q-p\|^2 - 2\epsilon L(a^2) + O(\epsilon^2) < \|q-p\|^2,\]
contradicting the hypothesis that $p$ is a local minimizer of the squared distance to $q$. 
\end{proof}

In Section \ref{sec:PyX2n} below, we will derive a contradiction to $\py(X_{2,n}) = k+1$ by showing that, in the notation of Theorem \ref{thm:PythagorasContradictionSetup}, either the length of $p$ is at most $2n+1$ or that condition (2) implies that $-L \in \Sigma_{X_{2,n}}^*$, contradicting condition (3). 

We will make frequent use of the following lemma, which says that if there is a nontrivial quadratic form in the $h_i$ which is identically zero, then the sum of squares of the $h_i$ cannot have length $k$. 

\begin{lemma}\label{lem:NontrivialSyzygyDropsLength}
Suppose that there is a nontrivial syzygy of the form $\sum_{1\leq i\leq j \leq k} c_{i,j}h_i h_j = 0$ for some $c_{i,j} \in \bbR$, not all zero. Then, 

\[\mathrm{length}\left(\sum_{ i = 1}^k h_i^2\right) \leq k -1.\]

In particular, if $h_1,h_2,\ldots, h_k$ are linearly dependent, then $ \length\left(\sum_{i = 1}^k h_i^2\right) \leq k-1.$
\end{lemma}

\begin{proof}

Let $A$ be the symmetric $k\times k$ matrix with entries $a_{i,i} = c_{i,i}$ and $a_{i,j} = \frac{1}{2}c_{i,j}$ when $j \neq i$, so that 

\[(h_1,h_2,\ldots, h_k)A(h_1,h_2,\ldots, h_k)^\top = \sum_{1\leq i\leq j \leq k}c_{i,j}h_ih_j = 0.\]
Let $\lambda$ be the eigenvalue of $A$ of largest magnitude. Note that $I - \frac{1}{\lambda} A$ is positive semidefinite of rank at most $k-1$ since the eigenvalues of $ \frac{1}{\lambda}A$ have magnitude at most 1. But then, 

\[(h_1,h_2,\ldots, h_k)\left(I - \frac{1}{\lambda}A\right)(h_1,h_2,\ldots, h_k)^\top = \sum_{i = 1}^k h_i^2,\]
so that $(I - \frac{1}{\lambda} A)$ is a Gram matrix for $\sum_{i = 1}^k h_i^2$ of rank at most $k-1$.

For the second claim, note that if $\sum_{i = 1}^k c_ih_i = 0$ is a linear dependence relation, then $\sum_{i = 1}^kc_ih_i h_j = 0$ is a nontrivial syzygy for any $j = 1,2,\ldots, k$. 
\end{proof}

\subsection{Compression Lemma}\label{sec:CompressionLemma}

To apply the theory described in Section \ref{sec:OptimalitySyzygies}, we need to understand the syzygies of forms in $R_1$ which generate a hyperplane in $R_2$. As a starting point, we record the following lemma regarding subspaces of matrices, which says that any sufficiently small subspace $W$ of matrices which does not intersect the variety of rank-one matrices has a nontrivial common kernel. Up to change of basis, this implies that we can consider $W$ as a subspace of a space of matrices with fewer columns. 

\begin{lemma}\label{lem:CompressionLemma}
Let $n\geq 3$ and let $W \subseteq \bbC^{3\times n}$ be a subspace of matrices with $\dim W = r \leq n$. Suppose that $W$ contains no rank one matrix. Suppose further that there is a full rank quadratic form $q \in \bbC[W]_2$ such that $\langle q ,f \rangle = 0$ for all $f \in (I(X_{2,n-1})\vert_W)_2$, i.e., $q$ is orthogonal to the restriction of the ideal of $X_{2,n-1}$ to $W$. 

Then, there is a nonzero vector $v \in \mathbb{C}^{n}$ such that $Mv = 0$ for all $M \in W$.
\end{lemma}

\begin{proof}
Let $M_1,M_2,\ldots, M_r \in W$ form a basis such that $q = \sum_{i = 1}^r x_i^2$. Then, for any quadratic form $f \in \bbC[W]_2$, $\langle q,f\rangle = \trace f$. The ideal $I(X)\vert_W$ is generated by the $2\times 2$ minors of $\sum_{i = 1}^r x_iM_i$. Since $\langle q,f \rangle = 0$ for all $f \in I(X)_2$, the $2\times 2$ minors of $\sum_{i = 1}^r x_iM_i$ have zero trace. In particular, this implies that for any pair of rows $\{i,j\}$ and columns $\{k,\ell\}$, the sum of $2\times 2$ minors given by $\left(\sum_{a = 1}^r(M_a)_{i,k}(M_a)_{j,\ell}\right) - \left(\sum_{a= 1}^r (M_a)_{j,k}(M_a)_{i,\ell}\right) $ vanishes.

For $i = 1,2,3$, let $T_i \in \bbC^{r \times n}$ be the matrix whose $j^{th}$ row is the $i^{th}$ row of $M_j$. Effectively, the $T_i$ are slices of the tensor in $\bbC^{3 \times n \times r}$ obtained by stacking the $M_j$ matrices.  We will show that $T_1,T_2,T_3$ have a nontrivial common kernel, which will imply that $M_1,M_2,\ldots, M_r$ have a nontrivial common kernel since for $v \in \bigcap_{i = 1}^3 \ker T_i$,

\[M_i v = \begin{bmatrix} e_i^\top T_1v\\ e_i^\top T_2 v\\ e_i^\top T_3 v \end{bmatrix} = 0.\] 

Observe that $T_i^\top T_j = T_j^\top T_i$ for all $i,j = 1,2,3$. Indeed, the $(k,\ell)$ entry of $T_i^\top T_j - T_j^\top T_i$ is 

\[\left(T_i^\top T_j\right)_{k,\ell} - \left(T_j^\top T_i\right)_{k,\ell} = \left(\sum_{a = 1}^r(M_a)_{i,k}(M_a)_{j,\ell}\right) - \left(\sum_{a= 1}^r (M_a)_{j,k}(M_a)_{i,\ell}\right) = 0,\]
where the last equality follows since the $2\times 2$ minors of $\sum_{i = 1}^rx_iM_i$ have zero trace.

We first show that, possibly up to a change of basis on $\spann \{T_1,T_2,T_3\}$, $\ker T_1 \cap \ker T_2 \neq 0$. Suppose first that $r < n$. Then, 

\[\dim \ker T_1^\top = r - \rk T_1 < n - \rk T_1 = \dim \ker T_1. \]
Moreover, for $v \in \ker T_1$, 

\[T_1^\top (T_2 v) = T_2^\top (T_1 v) = 0,\]
so that the image of $\ker T_1$ under $T_2$ is contained in $\ker T_1^\top$. It follows that the restriction $T_2 \vert_{\ker T_1}$ is not injective, i.e., $\ker T_1 \cap \ker T_2 \neq 0$. Suppose now that $r = n$. Recall that for any linearly independent square complex matrices $A$ and $B$, $\det(xA + yB)$ has nontrivial roots over $\bbC$ and therefore there is a matrix in $\spann_\bbC(A,B)$ which is singular. So, we may change basis on $\spann(T_1,T_2,T_3)$ if necessary so that $T_1$ is singular. If $T_2$ or $T_3$ is singular on $\ker T_1$, then we are done. Otherwise, $T_2\vert_{\ker T_1}$ and $T_3\vert_{\ker T_1}$ are both injective, and since $T_1$ is square $\dim \ker T_1^\top = \dim \ker T_1$. Therefore, $T_2\vert_{\ker T_1}$ and $T_3 \vert_{\ker T_1}$ are both isomorphisms, so that we can consider the linear map

\[A = (T_2\vert_{\ker T_1})^{-1} \circ (T_3 \vert_{\ker T_1}): \ker T_1 \to \ker T_1.\]
Let $\lambda$ be an eigenvalue of $A$ with eigenvector $v \in \ker T_1$. Then, 

\[ T_3v = T_2(Av) = \lambda T_2v.\]
In particular, this implies that $T_3 - \lambda T_2 \in \spann(T_1,T_2,T_3)$ has $\ker(T_3 - \lambda T_2) \cap \ker T_1 \neq \{0 \}$.

We now show that $\ker T_1 \cap \ker T_2 = \bigcap_{k = 1}^3 \ker T_k$. First, note that for any nonzero $z \in \bbC^r$, the rows of $\sum_{i = 1}^r z_i M_i$ span a subspace of dimension at least 2 and therefore  

\[\rk \begin{bmatrix} z^\top T_1\\ z^\top T_2\\ z^\top T_3\end{bmatrix} > 1.\]
Let $v \in \ker T_1 \cap \ker T_2$, and set $z = T_3v$. We compute that 

\[\begin{bmatrix} z^\top T_1\\ z^\top T_2\\ z^\top T_3\end{bmatrix} = \begin{bmatrix} v^\top T_3^\top T_1\\ v^\top T_3^\top T_2\\ v^\top T_3^\top T_3 \end{bmatrix} = \begin{bmatrix} v^\top T_1^\top T_3\\ v^\top T_2^\top T_3\\ v^\top T_3^\top T_3 \end{bmatrix} = \begin{bmatrix}0\\ 0\\ v^\top T_3^\top T_3 \end{bmatrix}.\]
It follows that $T_3^\top T_3 v = 0$. But then, since the $T_i$ record the rows of the $M_a$, this implies that $\sum_{i = 1}^r z_iM_i = 0$. Since the $M_i$ are a basis of $W$, this gives $z = 0$ and $v \in \ker T_3$. 
\end{proof}

We apply Lemma \ref{lem:CompressionLemma} in the case that $W$ is the complement of the kernel of a quadratic form $Q_L$ on $R_1$.  

\begin{proposition}\label{prop:CompressionForBiquadratics}
    Let $n \geq 3$ and set $R = \bbR[X_{2,n}]$ to be the (real) coordinate ring of $X_{2,n}$. Let $Q_L$ be the quadratic form on $R_1 \cong (\bbR^3)^* \otimes (\bbR^{n+1})^*$ induced by a nonzero linear functional $L \in R_2^*$ via $Q_L(f) = L(f^2)$. Suppose that $\ker Q_L$ is basepoint free on $X_{2,n}$ and $\dim \ker Q_L = (2n+2) + t$ for some $t \geq 0$. Then there are subspaces $A,B \subseteq \bbR^{n+1}$ with $A\cap B = 0$, $\dim A = n-t$, and $\dim B = t+1$ such that $(\bbR^3)^* \otimes B^* \subseteq \ker Q_L$.  
\end{proposition}

\begin{proof}
Let $W \subseteq \bbR^{3\times (n+1)}$ be the linear subspace defined by the common vanishing of the forms in $\ker Q_L$. Note that $W$ contains no rank one matrices by the hypothesis that $\ker Q_L$ is basepoint free. As a vector subspace, 
\[\dim W = (3n+3) - (2n +2 + t) = n+1 - t.\]

Note that $W$ is an $n+1-t\leq n+1$ dimensional subspace of $\bbR^{3 \times (n+1)}$ containing no rank-one matrices. Moreover, $Q_L$ is full-rank on $W$. Finally, $\langle Q_L, f\rangle = 0$ for each $f \in I(X_{2,n})\vert_W$ since $L$ vanishes on $I(X_{2,n})$ and thus for each $f \in I(X_{2,n})\vert_W$, $\langle Q_L, f \rangle = L(f)=0$. So, we can apply Lemma \ref{lem:CompressionLemma} to obtain a nonzero vector $v_1 \in \cap_{M \in W}\ker M$. Setting $B_1 = \spann(v_1)$ and $A_1$ to be a complementary subspace to $B_1$ completes the proof if $t = 0$. 

If $t \geq 1$, note that $W \subseteq \bbR^3 \otimes A_1 \cong \bbR^{3\times n}$ and $\dim W\leq n+1 - t \leq n$. Note that $Q_L$ is still full-rank on $W$ and orthogonal to $I(X_{2,n})$. So, $Q_L$ is also orthogonal to the copy of $I(X_{2,n-1})$ given by restricting $I(X_{2,n})$ to $(\bbR^3) \otimes A_1$. So, we can apply Lemma \ref{lem:CompressionLemma} again to obtain a vector $v_2 \in \bigcap_{M \in W} \ker M \subseteq A_1$. Thus, if $B_2 = \spann(v_1,v_2)$ and $A_2$ is a complementary subspace to $B_2$ in $\bbR^{n+1}$, it follows that $W \subseteq \bbR^3 \otimes A_2$ and $(\bbR^3)^* \otimes B_2^* \subseteq \ker Q_L$. 

Continuing this procedure of repeated applications of Lemma \ref{lem:CompressionLemma} for $t+1$ steps yields subspaces $B = B_{t+1}$ and $A = A_{t+1}$ satisfying the desired conclusion. 
\end{proof}

\subsection{Computing $\py(X_{2,n})$}

In this section, we use the tools from Theorem \ref{thm:PythagorasContradictionSetup} and Lemma \ref{lem:CompressionLemma} to prove that $\py(X_{2,n})\leq 2n+2$. Recall from Proposition \ref{prop:SigmaHasInterior} that the image of the sum-of-$2n+2$-squares map $\sigma_{2n+2}:R_1^{2n+2} \to R_2$ has interior in $R_2$. Fix a general point $p = \sum_{i = 1}^{2n+2}h_i^2$ on $\partial \, \overline{\mathrm{int}(\im \sigma_k)} \cap \mathrm{int}(\Sigma_{X_{2,n}})$ and fix $L$ to be the (unique up to positive scalar multiple) linear functional provided by Theorem \ref{thm:PythagorasContradictionSetup} which vanishes on $\langle h_1,h_2,\ldots, h_{2n+2}\rangle_2$ and is nonpositive on sums of squares of syzygies of the $h_i$. 

Our argument will proceed based on the dimension of the common kernel resulting from Lemma \ref{lem:CompressionLemma}. More precisely, let 

\begin{equation}\label{eq:sL}s(L) = \max \{k \; \vert \; \text{there exists a subspace } B \subseteq \bbR^{n+1}, \dim B = k+1, \text{ such that } (\bbR^3)^* \otimes B^* \subseteq \ker Q_L\}.\end{equation}

If $s(L) \geq 1$, we will make an inductive argument, appealing to the Pythagoras number of $X_{2,s(L)}$. If $s(L) = 0$, we need to analyze nontrivial syzygies of the forms $h_i$. Note that the case $s(L) = 0$ corresponds, after a change of basis if necessary, to matrices whose last column is compressed. Moreover, by Proposition \ref{prop:CompressionForBiquadratics}, if $s(L) = 0$, then $\ker Q_L = \langle h_1,h_2,\ldots, h_{2n+2}\rangle_1$. So, in the $s(L) = 0$ case, up to linear change of basis on $\bbR^3$ and orthogonal change of basis on $\langle h_1,h_2,\ldots, h_{2n+2}\rangle_1$, we can assume that $h_1 = x_1y_{n+1}$, $h_2 = x_2y_{n+1},$ and $h_3 = x_3y_{n+1}$. Here, and for the remainder of this section, we identify the coordinates $z_{ij} \in R_1$ with the bilinear forms $x_iy_j \in \bbR[x_1,x_2,x_3,y_1,\ldots, y_{n+1}]$. 

To analyze syzygies of the forms $h_i$ in the $s(L) = 0$ case, we study ordered triples of elements of $R_1$. Let 

\[L^{\oplus 3}:R_2^3 \to \bbR \text{ be given by } L^{\oplus 3}(f,g,h) = L(f) + L(g)+ L(h).\]

Similarly, set $B_L^{\oplus 3}$ to be the bilinear form on $R_1^3\times R_1^3$ with 

\[B_L^{\oplus 3}((f_1,f_2,f_3),(g_1,g_2,g_3)) = L^{\oplus 3}(f_1g_1, f_2g_2, f_3g_3)\] 
and $Q_L^{\oplus 3}$ to be the quadratic form on $R_1^3$ given by $Q_L^{\oplus 3}(f) = B_L^{\oplus 3}(f,f)$. 

We also fix a subspace $V \subseteq R_1^3$ given by 

\begin{equation}\label{eq:Vdefn}V = \{(x_2\ell_3 - x_3\ell_2,\,
 x_3\ell_1 - x_1\ell_3,\,
 x_1\ell_2 - x_2\ell_1)\; \vert\; \ell_1,\ell_2,\ell_3 \text{ are linear forms in } y_1,y_2,\ldots, y_n\}\end{equation}
 and a subspace $W\subseteq R_1^3$ given by 

 \begin{equation}\label{eq:Wdefn}W = \{(x_1m, x_2m, x_3m)\; \vert \; m \text{ is a linear form in } y_1,y_2,\ldots, y_n\}.
 \end{equation}

\begin{lemma}\label{lem:SpecialSyzygies}

Let $s(L)$, $V$ and $W$ be defined as in Equations \eqref{eq:sL},\eqref{eq:Vdefn}, and \eqref{eq:Wdefn}, respectively. Suppose that $s(L) = 0$ and that bases are chosen so that $h_1 = x_1y_{n+1}$, $h_2 = x_2y_{n+1}$, and $h_3 = x_3y_{n+1}$. Then, 

\begin{enumerate}
\item If $(a_1,a_2,a_3) \in V$, then $\sum_{i = 1}^3a_ih_i = 0$.
\item $\dim V = 3n$ and $\dim W = n$.
\item $W \cap V = 0$.
\item $B_L^{\oplus 3}(v,w) =0$ for all $v \in V$ and $w \in W$. 
\end{enumerate}

\end{lemma}

\begin{proof}
Given any linear forms $\ell_1,\ell_2,\ell_3$ in the variables $y_1,y_2,\ldots, y_n$, we have 

\[\begin{aligned}
(x_2\ell_3 - x_3\ell_2)h_1 + (x_3 \ell_1 - x_1 \ell_3)h_2 + (x_1\ell_2 - x_2\ell_1)h_3 &= (x_3h_2 - x_2h_3)\ell_1 + (x_1h_3 - x_3h_1)\ell_2 + (x_2h_1 - x_1h_2)\ell_3\\
&= 0
\end{aligned}\]
since $(x_ih_j - x_jh_i) = x_ix_jy_{n+1} - x_jx_iy_{n+1} = 0$ for each $i,j = 1,2,3$. Since the three linear forms can be chosen independently, the dimension of the space $V$ is $3n$. 

Note that $\dim W = n$ since it has the same dimension as the space of linear forms in the variables $y_1,y_2,\ldots, y_n$. 

By comparing the $x_i$ monomials appearing in each coordinate of elements of $V$ and $W$, we see that $W \cap V = 0$. 

Finally, given 
$v = (x_2\ell_3 - x_3\ell_2,  x_3\ell_1 - x_1\ell_3, x_1\ell_2 - x_2\ell_1) \in V$ and $w = (x_1m, x_2m, x_3m) \in W$, we compute that 

\[(x_2\ell_3 - x_3\ell_2)x_1m + (x_3 \ell_1 - x_1 \ell_3)x_2m + (x_1\ell_2 - x_2\ell_1)x_3m = 0\]
so that 

\[\begin{aligned}B_L^{\oplus 3}(v,w) = L\left((x_2\ell_3 - x_3\ell_2)x_1m + (x_3 \ell_1 - x_1 \ell_3)x_2m + (x_1\ell_2 - x_2\ell_1)x_3m\right) = 0.\end{aligned}\]
\end{proof}

We show next that for $n \geq 4$, the space $V$ intersects $(\ker Q_L)^3$ nontrivially when $s(L) = 0$. This will ultimately imply that under these conditions, there is a nontrivial quadratic form in the $h_i$ which vanishes identically. 

\begin{proposition}\label{prop:dimVintersectKer}
Suppose that $n\geq 4$ and $s(L) = 0$. Then, $\dim \left(V \cap (\ker Q_L)^3\right) \geq 1$.
\end{proposition}

\begin{proof}
Since $s(L) = 0$, it follows from Proposition \ref{prop:CompressionForBiquadratics} that $\ker Q_L = \langle h_1,h_2,\ldots, h_{2n+2}\rangle_1$. Next, $\dim W \cap (\ker Q_L)^3 = 0$ and $\dim \left(R_1/\ker Q_L\right)^3 = 3(n+1) = 3n+3$. Since $V$ and $W$ are orthogonal with respect to $B_L^{\oplus 3}$, $\dim W \cap (\ker Q_L)^3 = 0$, and $\dim V + \dim W = 4n$, it follows that $\dim (V \cap (\ker Q_L)^3) \geq 4n - (3n + 3) = n-3$. \end{proof}

The dimension count in Proposition \ref{prop:dimVintersectKer} allows us to derive contradictions to the optimality conditions in Theorem \ref{thm:PythagorasContradictionSetup}. Our ultimate proof that $\py(X_{2,n})\leq 2n+2$ will rely on induction with $n = 3$ as a base case. So, we begin with a treatment of the $n =3$ case. 

\begin{proposition}\label{prop:n=3_contradiction}
If $n = 3$, then either $\mathrm{length}(\sum_{i = 1}^{8}h_i^2) \leq 7$ or $Q_L^{\oplus 3}$ is negative semidefinite on $R_1^3$.     
\end{proposition}
\begin{proof}
First, observe that $\ker Q_L = \langle h_1,h_2,\ldots, h_8\rangle$. This follows since the variety $X_{2,3}$ satisfies property $N_{2,3}$ \cite{rubei_resolutions_2007} and  $\langle \ker Q_L \rangle_2$ is a proper subspace of $R_2$. Therefore $\codim \ker Q_L \geq 4$ and thus $\dim \ker Q_L \leq 8$. 

Next, $s(L) = 0$. If $s(L)\geq 1$, then there would be two linear forms $m_1,m_2$ in the variables $y_1,y_2,y_3,y_4$ such that $\ker Q_L$ contains the six-dimensional space $B = \spann \{x_im_1, x_im_2\; \vert \; i = 1,2,3\}.$ However, if $A = \spann \{x_i\ell_1,x_i\ell_2\; \vert\; i = 1,2,3\}\subseteq R_1$ is a subspace complementary to $B$, then $\dim (\ker Q_L \cap A) = 8-6 = 2$, but two forms cannot generate a hyperplane in $R(X_{1,2})_2$. In particular, we can assume that $h_1 = x_1y_{4}, h_2 = x_2y_{4},$ and $h_3 = x_3y_{4}$. This in turn implies that $W \cap (\ker Q_L)^3 = 0$ since $\dim W \cap (\ker Q_L)^3 \leq s(L)$. 

If $V \cap (\ker Q_L)^3 \neq 0$, then any nonzero $(a_1,a_2,a_3) \in V \cap (\ker Q_L)^3$ is a nontrivial syzygy of $h_1,h_2,h_3$ whose components lie in $\langle h_1,h_2,\ldots,h_8\rangle$. Therefore, there is a nontrivial quadratic form in the $h_i$'s which vanishes identically. By Lemma \ref{lem:NontrivialSyzygyDropsLength}, this implies that $\mathrm{length}(p) \leq 7$.

Now, if $V \cap (\ker Q_L)^3 = 0$, then $Q_L^{\oplus 3}$ is negative definite on the $9$-dimensional space $V$. Indeed, by Theorem \ref{thm:PythagorasContradictionSetup}(2), if $(a_1,a_2,a_3) \in V$, then $L(a_1^2 + a_2^2 + a_3^2) \leq 0$, and $L(a_1^2 + a_2^2 + a_3^2) = 0$ implies that $a_i \in \ker Q_L$ for each $i= 1,2,3$ and therefore $a_1=a_2=a_3 = 0$. 

Next, we check that $Q_L^{\oplus 3}$ is negative definite on $W$. Let $w = (x_1m,x_2m,x_3m) \in W$ for some linear form $m$ in the variables $y_1,y_2,\ldots, y_n$. Then, 

\[Q_L^{\oplus 3}(w) = L((x_1^2 + x_2^2 + x_3^2)m^2).\]

On the other hand, since $(x_2m, -x_1m,0), (-x_3m,0,x_1m), (0,x_3m,-x_2m) \in V$, it follows that 

\[L((x_1^2 + x_2^2 + x_3^2)m^2) = \frac{1}{2}\left(L((x_1^2 + x_2^2)m^2) + L((x_1^2 + x_3^2)m^2) + L((x_2^2 + x_3^2)m^2)\right) < 0.\]

Passing to the quotient $(R_1/\ker Q_L)^3$, we see that $Q_L^{\oplus 3}$ is negative definite on $(R_1/\ker Q_L)^3$ since $V \cap (\ker Q_L)^3 = W \cap (\ker Q_L)^3 = 0$, $\dim V + \dim W = 12 = \dim (R_1/\ker Q_L)^3$, and $B_L^{\oplus 3}(v,w) = 0$ for any $v \in V$ and  $w \in W$. So, $Q_L^{\oplus 3}$ is negative definite on $(R_1/\ker Q_L)^3$ and thus negative semidefinite on $R_1^3$. \end{proof}

We are now prepared to prove the main theorem of this section. 

\begin{theorem}\label{thm:PythagorasX2nComputation}
$\py(X_{2,n}) = 2n+2$. 
\end{theorem}
\begin{proof}

 If $n = 1$, then $X_{2,1}$ is a variety of minimal degree, so that $\py(X_{2,1}) = \dim(X_{2,1}) + 1 = 4 = 2(1) + 2$ \cite{blekherman_low-rank_2017}. If $n = 2$, then $X_{2,2}$ is a variety of almost minimal degree, so that $\py(X_{2,2}) = \dim(X_{2,2}) + 2 = 6 = 2(2) + 2$ \cite{broglia_gram_2017}. 

When $n\geq 3,$ Corollary \ref{cor:GeneralSegreQPBounds} implies that $\py(X_{2,n}) \geq 2n+2$, so that it suffices to show that $\py(X_{2,n}) \leq 2n+2$. We prove this upper bound by induction on $n$.

In the base case $n = 3$, suppose for the sake of a contradiction that 
\(M=
\partial\overline{\operatorname{int}(\operatorname{im}\sigma_8)}
\cap \operatorname{int}(\Sigma_{X_{2,3}})\)
is nonempty, and let
\(p=\sum_{i=1}^{8}h_i^2 \)
be a general element of \(M\). By Proposition~\ref{prop:n=3_contradiction}, either
\(Q_L^{\oplus 3}\) is negative semidefinite
or
\(\operatorname{length}(p)\le 7\).
The first possibility implies that
\(-L\in\Sigma_{X_{2,3}}^*\) 
contradicting Theorem~
\ref{thm:PythagorasContradictionSetup}(3).
The second possibility contradicts
Theorem~\ref{thm:PythagorasContradictionSetup}(4).
Therefore 
$\operatorname{py}(X_{2,3})\le 8 = 2(3) + 2$.

Now suppose that $n \geq 4$ and that $\py(X_{2,k})\leq 2k+2$ for all $k < n$. Similarly to the $n = 3$ case, assume for contradiction that \(
M=\partial\overline{\operatorname{int}(\operatorname{im}\sigma_{2n+2})}
  \cap\operatorname{int}(\Sigma_{X_{2,n}})
\)
is nonempty. Let \(p=\sum_{i=1}^{2n+2}h_i^2\) be a general point of \(M\), and let \(L\) be the functional given by Theorem ~\ref{thm:PythagorasContradictionSetup}. Note that $\langle h_1,h_2,\ldots, h_{2n+2}\rangle_1 \subseteq \ker Q_L$. Since $\length(p) = 2n+2$ by Theorem \ref{thm:PythagorasContradictionSetup}, the forms $h_1,h_2,\ldots, h_{2n+2}$ are linearly independent by Lemma \ref{lem:NontrivialSyzygyDropsLength}, so that $\dim \ker Q_L = (2n+2) + t$ for some $t\geq 0$. 

Since $X_{2,n}$ satisfies property $N_{2,3}$ and since $\langle \ker Q_L \rangle_2 \neq R_2$ by hypothesis, it follows that the codimension of $\ker Q_L$ in $R_1$ is at least $4$ and therefore $t \leq 3(n+1) - 4 -(2n +2) = n-3$.  

Recall from Equation \eqref{eq:sL} that $s(L)\geq 0$ is the maximum $k$ such that there is a $k+1$ dimensional subspace $B\subseteq \bbR^{n+1}$ with $(\bbR^3)^* \otimes B^*\subseteq \ker Q_L$. Since the linear functional $L$ is fixed, we simplify notation and write $s = s(L)$. By Proposition \ref{prop:CompressionForBiquadratics}, $s \geq t$. 

If $s = 0$, choose bases so that $h_1 = x_1y_{n+1}, h_2 = x_2y_{n+2},$ and $h_3 = x_3y_{n+1}$. Then $\ker Q_L = \langle h_1,h_2,\ldots, h_{2n+2}\rangle_1$ and $V \cap (\ker Q_L)^3 \not = 0$ by Proposition \ref{prop:dimVintersectKer}. In particular, there is a syzygy $\sum_{i =1}^{3}a_ih_i$ with $a_i \in \langle h_1,h_2,\ldots, h_{2n+2} \rangle_{1}$ not all zero. By Lemma \ref{lem:NontrivialSyzygyDropsLength}, this implies that $\length(p) \leq 2n+1$, a contradiction. 

So, $s \geq 1$. Let $A,B \subseteq \bbR^{n+1}$ be subspaces such that $\dim A = n-s$, $\dim B = s+1$, $A\cap B = 0$, and such that $(\bbR^3)^* \otimes B^* \subseteq \ker Q_L$. Note that 

\[\dim \left(\ker Q_L \cap (\bbR^3)^* \otimes A^*\right) = (2n+2) + t - (3(s+1)) \leq 2(n-s) -1.\]

After applying an orthogonal change of coordinates if necessary,  we obtain $\tilde{h}_1,\tilde{h}_2,\ldots, \tilde{h}_{2n+2}$ such that $\langle h_1,h_2,\ldots, h_{2n+2}\rangle = \langle \tilde{h}_1,\tilde{h}_2, \ldots, \tilde{h}_{2n+2}\rangle$ and such that $\tilde{h}_j \in (\bbR^3)^* \otimes B^*$ for $2(n-s)\leq j \leq 2n+2$. But then, for $2(n-s)\leq j\leq 2n+2$, each $\tilde{h}_j$ is a bilinear form on $\bbP^2 \times \bbP B \cong X_{2,s}$, where $s \leq n-1$. By the inductive hypothesis, 

\[\length\left(\sum_{i = 2(n-s)}^{2n+2}\tilde{h}_i^2\right) \leq 2s + 2.\]

But then,

\[\begin{aligned}
\length(p) &= \length\left(\sum_{ i = 1}^{2n+2} h_i^2\right)\\
&= \length\left(\sum_{i = 1}^{2n+2} \tilde{h}_i^2\right)\\
& \leq \length \left(\sum_{i = 1}^{2(n-s)-1} \tilde{h}_i^2\right) + \length \left(\sum_{i = 2(n-s)}^{2n+2}\tilde{h}_i^2\right)\\
& \leq (2n - 2s - 1) + (2s + 2)\\
& \leq 2n + 1.
\end{aligned}\]

This contradicts Theorem \ref{thm:PythagorasContradictionSetup}, and therefore $\py(X_{2,n}) \leq 2n+2$. \end{proof}

We note that in the $n = 3$ case, it was necessary to argue using the negative semidefiniteness of the quadratic form $Q_L$. However, for $n \geq 4$, we were always able to derive a contradiction to Theorem \ref{thm:PythagorasContradictionSetup} based on the length of $p$. 

\begin{corollary}\label{cor:TighterUpperBoundsKnowing2n}
    Let $m \geq 3$. Then, $\py(X_{m,n}) \leq m(n+1)$. 
\end{corollary}

\begin{proof}
Let $I = I(X_{2,n}) \subseteq \bbR[z_{i,j}\; \vert \;1\leq i \leq 3, 1\leq j \leq n+1]$ and let $J$ be the ideal generated by the image of $I$ under the inclusion $\bbR[z_{i,j}\; \vert \; 1\leq i\leq 3,1\leq j \leq n+1] \hookrightarrow \bbR[z_{i,j}\; \vert \; 1\leq i \leq m+1, 1 \leq j \leq n+1]$, and let $Y = \cV(J)$. Then, $X_{m,n} \subseteq Y$, so that 

\[\py(X_{m,n}) \leq \py(Y) \leq (2n+2) + (m-2)(n+1) = m(n+1).\]
\end{proof}

\section{Ranks of Extreme Rays of Hankel Spectrahedra of $X_{2,n}$}\label{sec:ExtremeRayRanks}

In this section, we study ranks of extreme rays of the dual cones to cones of sums of squares on the varieties $X_{2,n}$. Recall that for $L \in \Sigma_X^*$, we define $\rk L$ to be the rank of the quadratic form $Q_L$ on $R_1$ defined by $Q_L(f) = L(f^2)$. The Hankel index of $X$, denoted $\eta(X)$, is the minimum rank of an extreme ray of $\Sigma_{X}^*$ which is not a point evaluation. To obtain a lower bound on the ranks of non-point evaluation extreme rays, we start with the case of $X_{2,2}$, where it is known that all non-point evaluation extreme rays have rank 4, and argue that extreme rays of rank $4$ lift to $X_{2,n}$ for all $n\geq 2$. 

\begin{remark}
To lighten the notation in this section, we use $\Sigma_{m,n}$ in place of $\Sigma_{X_{m,n}}$. Note that this is a different meaning for $\Sigma_{m,n}$ than notation common in the literature. Similarly, we will use $P_{m,n}$ to denote the cone of nonnegative quadratic forms on $X_{m,n}$.
\end{remark}

\begin{proposition}[see {\cite[Proposition 3.5]{blekherman_sums_2015}}]\label{prop:Segre22Hankel}
If $L\in \Sigma_{2,2}^* \setminus P_{2,2}^*$ is an extreme ray of $\Sigma_{2,2}^*$, then $\rk L = 4$.  
\end{proposition}

\begin{proof}
The variety $X_{2,2}$ is arithmetically Cohen-Macaulay of almost minimal degree, so that $\dim \ker Q_L = \dim(X_{2,2}) + 1 = 5$ by \cite[Proposition 3.5]{blekherman_sums_2015}. Therefore $\rk L = \dim R_1 - 5 = 4$.
\end{proof}

We next describe how to lift extreme rays of a given rank from one Segre variety to another whose factors are higher dimensional. We first state a more general criterion which allows for lifting. Recall that a linear functional $L \in R_2^*$ generates an extreme ray of $\Sigma_X^*$ if and only if $L(f^2) \geq 0$ for all $f \in R_1$ and $\dim (R/\langle \ker Q_L \rangle)_2 = 1$ \cite{blekherman_positive_2015}.  

\begin{proposition}\label{prop:GeneralLift}
Suppose that $Y  \subseteq \bbP^{s+r}$ is a totally real, nondegenerate variety. Let $U \cong \bbP^s \subseteq \bbP^{s+r}$ be a real linear space and suppose that $X \subseteq U \cap Y$ is a totally real variety which is nondegenerate in $U$. Suppose further that the ideal of $X$ in $\bbP^{s+r}$ is given by $I(X) = I(Y) + I(U)$.

Then, if $L \in \Sigma_X^*$ is an extreme ray with $\rk L >1$, there exists an extreme ray $\hat{L} \in \Sigma_Y^*$ with $\rk \hat{L} = \rk L$.
\end{proposition}

\begin{proof}
Choose coordinates on $\bbP^{s+r}$ such that its coordinate ring is $S = \bbR[x_0,x_1,\ldots, x_{s+r}]$ and the ideal of $U \subseteq \bbP^{s+r}$ is $I(U) = \langle x_{s+1}, \ldots, x_{s+r}\rangle$. Denote by $\phi:S \to \bbR[U] = \bbR[x_0,x_1,\ldots, x_s]$ the quotient map. 

For $f \in (S/I(Y))_2$, let $\hat{L}(f) = L(\phi(f))$.
%
This is a well-defined linear functional. If $g \in (I(Y))_2$, then $\phi(g)$ vanishes on $U \cap Y$ so that $\phi(g) \in I(X)$. Thus, 

\[\hat{L}(f + g) = L\left(\phi(f + g)\right) = L\left(\phi(f)\right). \]

Now, $\hat{L} \in \Sigma_Y^*$ since for $f \in (S/I(Y))_1$, we have  

\[\hat{L}(f^2) = L(\phi(f)^2) \geq 0.\]

To see that $\rk \hat{L} = \rk L$ and that $\hat{L}$ is an extreme ray of $\Sigma_Y^*$, note first that $\langle \ker Q_{\hat{L}} \rangle = \langle \ker Q_L\rangle + I(U)$. So, 

\[\rk \hat{L} = (r+s + 1) - (\dim \ker Q_L + r) = s+1 - \dim \ker Q_L = \rk L.\]

Moreover, 

\[S/(I(Y) + \langle \ker Q_{\hat{L}}\rangle ) 
\cong\bbR[U]/(I(X) + \langle \ker Q_{L}\rangle).\]
So, the degree 2 parts of these rings have the same dimension. In particular, this implies that $\hat{L}$ is extreme in $\Sigma_Y^*$ if and only if $L$ is extreme in $\Sigma_X^*$.
\end{proof}

Proposition \ref{prop:GeneralLift} specializes to Segre varieties $X_{m,n}$ and $X_{m',n'}$ if $(m,n)\leq (m',n')$.

\begin{corollary}\label{cor:SegreLift}
Let $(m,n)\leq (m',n')$ and suppose that there is an extreme ray $L \in \Sigma_{{m,n}}^*$ with $\rk L = k$. Then, there is an extreme ray $\hat{L} \in \Sigma_{{m',n'}}^*$ with $\rk \hat{L} = k$.  
\end{corollary}

\begin{proof}
The result follows from Proposition \ref{prop:GeneralLift} by taking $X = X_{m,n}$, $Y = X_{m',n'}$, and $U$ the linear space of matrices whose last $(m'-m)$ rows and $(n'-n)$ columns are set equal to zero.
\end{proof}

\begin{corollary}\label{cor:SegreHankel}
Let $m,n\geq 2$. The Hankel index of $X_{m,n}$ is $\eta(X_{m,n}) = 4$.
\end{corollary}

\begin{proof}
By Proposition \ref{prop:Segre22Hankel} and Corollary \ref{cor:SegreLift}, there is an extreme ray of $\Sigma_{m,n}^*$ of rank $4$. So $\eta(X_{m,n}) \leq 4$. On the other hand, $X_{m,n}$ satisfies property $N_{2,3}$ \cite{rubei_resolutions_2007}, meaning that the first 3 maps in its minimal free resolution are given by matrices whose entries are linear forms, so $\eta(X_{m,n}) \geq 3+1 = 4$ by \cite{blekherman_sums_2017}.
\end{proof}

Having established lower bounds on the ranks of non-point evaluation extreme rays of $\Sigma_{m,n}^*$, we turn our attention to the case $m =2$ and provide upper bounds on such ranks.

\begin{proposition}\label{prop:HankelUpperBound}
    Let $L \in \Sigma_{{2,n}}^*$ generate an extreme ray and set $r = \rk(L)$. Then,
    
    \[{r+1\choose 2}\leq 1+ 3{n+1\choose 2}.\]
\end{proposition}

\begin{proof}
If $L$ generates an extreme ray of $\Sigma_{X_{2,n}}^*$, then $\ker Q_L$ needs to generate a hyperplane in $R_2$. Since the maximum dimension of a subspace of $R_2$ generated by an $s$-dimensional subspace of $R_1$ is $s\dim R_1 - {s \choose 2}$ and since $\dim \ker Q_L = (3n+3) - r$, $\dim R_1 = 3n +3$, and $\dim R_2 = 6{n+2 \choose 2}$, it follows that 

\[((3n+3)- r)(3n+3) - {(3n + 3) - r \choose 2} \geq 6 {n+2 \choose 2} - 1.\]

Rearranging the left hand side gives 

\[{(3n+3) + 1 \choose 2} - {r+1 \choose 2} \geq 6 {n+2 \choose 2} - 1.\]

Therefore

\[{r+1 \choose 2} \leq 1+ {(3n+3) + 1 \choose 2} - 6 {n+2 \choose 2},\]
and the claim follows by simplifying the right hand side. \end{proof}

\begin{remark}\label{rem:ExtremeRayRankUpperBound}
For $n = 3,4,5,6$, Proposition \ref{prop:HankelUpperBound} yields upper bounds of $r \leq 5$, $r\leq 7$, $r \leq 9$, and $r\leq 10$, respectively. Asymptotically, $r \leq \sqrt{3}n + o(n)$ as $n \to \infty$.
\end{remark}

In the remainder of this section, we construct extreme rays of larger rank. To construct an extreme ray of rank $r$, we consider a degree-preserving graded ring map $\phi: S \to \bbR[y_0,\dots, y_r]$ and define a linear functional $L \in S_2^*$ by $L(f) = \trace(\phi(f))$. Here, if $g = \sum_{0\leq i \leq j \leq r}g_{i,j}y_iy_j$, then $\trace(g) = \sum_{i = 0}^r g_{i,i}$. 

\begin{remark}\label{rem:TraceFreeAndIso} We translate conditions of extremality for $L$ to conditions on the map $\phi$ using the following observations.
\begin{enumerate}
\item The linear functional $L\in S_2^*$ defines an element of $R_2^*$ if and only if $\trace(\phi(g)) = 0$ for all $g \in I_2$. 
\item If $\trace(\phi(g)) = 0$ for all $g\in I_2$, and $Q_L$ is the associated quadratic form on $R_1$, then there are degree preserving isomorphisms

\[R/\langle \ker Q_L \rangle \cong S/(I + \langle \ker Q_L \rangle) \cong \bbR[y_0,\dots, y_r]/\langle \phi(I)\rangle.\]
In particular, $\dim_\bbR \left(R/\langle \ker Q_L \rangle\right)_2 = 1$ if and only if $\langle \phi(I) \rangle_2$ is a hyperplane in $\bbR[y_0,\dots, y_r]_2$.
\end{enumerate}
\end{remark}

\begin{proposition}\label{thm:ExtremeRaynplus2}
For $3\leq n \leq 60$, there are extreme rays $L \in \Sigma_{{2,n}}^*$ with $\rk L = n+2$.
\end{proposition}

\begin{proof}
Consider the following $3 \times (n+1)$ matrix of linear forms in $\bbR[y_0,y_1,\dots y_{n+1}]$, where $a_0,\ldots, a_n$ are distinct real numbers.

\[M = \begin{bmatrix} y_0 & y_1 & \dots & y_{n-1} & y_n\\ y_{n+1} + a_0y_0 & y_{n+1} + a_1y_1 & \dots & y_{n+1}+ a_{n-1}y_{n-1} & y_{n+1} + a_{n}y_n\\ y_{n+1} + \frac{1}{a_0 - a_n}y_n & y_{n+1} + \frac{1}{a_1 - a_n}y_n & \dots & y_{n+1} + \frac{1}{a_{n-1}-a_n}y_n & \sum_{i = 0}^{n-1}\frac{1}{a_i - a_n}y_i\end{bmatrix}\]
Note that if $f\in \bbR[y_0,\ldots, y_{n+1}]$ is a $2\times 2$ minor of $M$, then $\trace(f) = 0$.

Define $\phi:S \to \bbR[y_0,\ldots, y_{n+1}]$ by $\phi(z_{i,j}) = m_{i,j}$. Then, $\langle \phi(I)\rangle$ is generated by the $2\times 2$ minors of $M$, and therefore $\trace(\phi(f))$ vanishes for all $f \in I$ by the above observation. So, $L(f) = \trace(\phi(f))$ defines an element of $R_2^*$.

Next, the quadratic form $Q_L$ is positive semidefinite. Indeed, if $f \in R_1$, then

\[Q_L(f) = L(f^2) = \trace(\phi(f^2)) = \trace((\phi(f))^2) \geq 0.\]

So, by Remark \ref{rem:TraceFreeAndIso}, it remains to show that $\phi(I_2)$ is the entirety of the trace-free hyperplane $H$ in $\bbR[y_0,\ldots, y_{n+1}]_2$. To do this, we consider the restriction $\phi\vert_I:I_2 \to H$ and compute the rank of $D\left(\phi\vert_I\right)$, the Jacobian of $\phi$ restricted to $I \subseteq S$. Since $\phi\vert_I$ is linear, the entries of the ${n+3\choose 2} \times 3{n+1 \choose 2}$ Jacobian with respect to the monomial basis are simply the coefficients of the ${n+3\choose 2}$ monomials $y_iy_j$ in each of the $3{n+1 \choose 2}$ minors which generate $I$. 

To show existence of an extreme ray with the desired rank, we specialize to $a_i = i$ for $i = 0,\ldots, n$ and check that the rank of $D(\phi_I)$ is equal to the dimension of $H$ using \texttt{Macaulay2}. 
\end{proof}

In the study of extreme rays of $\Sigma_X^*$ for general varieties $X$, there can be gaps in the ranks \cite{blekherman_extreme_2017}. That is, for some varieties, it has been observed that there are integers between the Hankel index and the maximum observed rank of an extreme ray of $\Sigma_{X}^*$ which are not realizable as the rank of an extreme ray of $\Sigma_{X}^*$. Using the lifting argument of Corollary \ref{cor:SegreLift}, we see that there are no gaps in the ranks between $4$ and $n+2$.

\begin{corollary}\label{cor:SegreHankelRanks}
    Suppose $2\leq n\leq 60$ and $r$ is an integer with $4\leq r \leq n+2$. There is an extreme ray of $\Sigma_{{2,n}}^*$ of rank $r$. 
\end{corollary}

\begin{proof}
Fix integers $2\leq n \leq 60$ and $4\leq r\leq n+2$. By Proposition \ref{prop:Segre22Hankel} and Proposition \ref{thm:ExtremeRaynplus2}, there is an extreme ray of $\Sigma_{{2,r-2}}^*$ of rank $r$. If $r -2 = n$, then we are done. Otherwise, $r-2 < n$ and there exists an extreme ray of $\Sigma_{{2,n}}^*$ of rank $r$ by Corollary \ref{cor:SegreLift}.
\end{proof}

\bibliography{references}
\end{document}